\documentclass[11pt]{article}
\usepackage{amsmath, amssymb, amsthm, enumerate, booktabs, accents, framed, graphicx, array, color, multirow, mathrsfs, cases, euscript, bm, multicol, caption, subfigure}

\usepackage[utf8]{inputenc}
\usepackage[colorlinks,citecolor=blue,urlcolor=blue]{hyperref}
\usepackage[usenames,dvipsnames,svgnames,table]{xcolor}
\usepackage{a4wide}

\allowdisplaybreaks[4]

\numberwithin{equation}{section} 

\theoremstyle{plain}
\newtheorem{theorem}{Theorem}[section]
\newtheorem{lemma}[theorem]{Lemma}

\newtheorem{proposition}[theorem]{Proposition}

\theoremstyle{definition}

\newtheorem{definition}[theorem]{Definition}

\def\bD{\mathbb D}
\def\D{\mathbb D}
\def\E{\mathbb E}
\def\bE{\mathbb E}

\def\N{\mathbb N}
\def\bN{\mathbb N}
\def\bP{\mathbb P}

\def\bR{\mathbb R}
\def\R{\mathbb R}

\def\cA{\mathcal A}

\def\cF{\mathcal F}
\def\cG{\mathcal G}
\def\cH{\mathcal H}

\newcommand{\ud}{\ensuremath{ \mathrm{d}} }

\def\Var{\mathrm{Var}}
\def\Cov{\mathrm{Cov}}

\def\e{\varepsilon}

\newcommand*{\one}{{{\rm 1\mkern-1.5mu}\!{\rm I}}}

\begin{document}

\title{One-dimensional stochastic wave equations with heat-kernel correlated noise}

\date{}

\author{Yuhui Guo\thanks{Y. Guo: School of Mathematical Sciences, Ocean University of China, Qingdao, Shandong, 266100, China. \textit{Email:} \url{guoyuhui@ouc.edu.cn}.}  ~~and~~ 
Wangjun Yuan\thanks{W. Yuan: Department of Mathematics, Southern University of Science and Technology, Shenzhen, China. \textit{Email:} \url{ywangjun@connect.hku.hk} }}
\maketitle

\begin{abstract}
We consider the one-dimensional hyperbolic Anderson model driven by Gaussian noise whose covariance function is the heat kernel.
We first establish the existence and uniqueness of the solution, and then prove that the solution is strictly stationary and ergodic in the spatial variable.
For the centered spatial integral $F_R(t)=\int_{-R}^R (u(t,x)-1)\,\mathrm{d}x$, we determine the asymptotic covariance and prove that, for each fixed $t>0$, $F_R(t)$ normalized by its standard deviation converges to a standard normal random variable, with a total variation bound of order $R^{-1/2}$.
Finally, we establish the corresponding functional central limit theorem for $\{R^{-1/2}F_R(t)\}_{t\ge0}$.
\end{abstract}



\section{Introduction}
\label{sec:intro}

Stochastic partial differential equations (SPDEs) are used to describe physical phenomena affected by randomness, see \cite{Da1992Stochastic,Dalang1999Extending,Walsh1986An} for some  seminal works.
The stochastic wave equation is one of the canonical models in the theory of SPDEs. In its linear multiplicative form, known as the hyperbolic Anderson model (HAM), the one-dimensional equation takes the form
\begin{equation} \label{eq-HAM}
    \begin{cases}
         \dfrac{\partial^2}{\partial t^2} u(t,x) = \Delta u(t,x) + u(t,x)\dot W(t,x), & t\geq0, x\in\bR,\\
         u(0,\cdot)= 1, \quad \dfrac{\partial}{\partial t} u(0, \cdot)=0, &
    \end{cases}
\end{equation}
where $\Delta$ is the Laplacian operator in the spatial variable and $\dot W$ is a Gaussian noise.

Our first concern is whether a Skorohod solution to HAM \eqref{eq-HAM} exists and is unique.
Most existing works consider noise whose covariance is a product of a time covariance and a spatial covariance:
\begin{equation*}
    \bE \left[ \dot W(t,x) \dot W(s,y) \right] = \Lambda(t-s)\gamma(x-y),
\end{equation*}
where the temporal and spatial covariance kernels may be understood in the sense of distributions.
For existence and uniqueness results, we refer to \cite{Walsh1986An,Chen2015Moment} for space-time white noise, to \cite{Dalang1999Extending} for noise that is white in time and homogeneous in space, and to \cite{Balan2015SPDEs} for noise that is white in time and fractional in space with Hurst index $H\in(1/4,1/2)$ and an affine multiplicative coefficient.
Existence and uniqueness of Skorohod solutions to HAM have also been studied for noise that is fractional in time and homogeneous in space \cite{Balan2016Intermittency,Chen2025Solving}, and for more general Gaussian noise with a product covariance \cite{Balan2017Hyperbolic}.
For time-independent Gaussian noise, see \cite{Balan2022Exact,Chen2023Interpolating} for results on Skorohod solutions.

In the present article, we study HAM driven by Gaussian noise whose temporal and spatial covariance cannot be separated in this way.
To be more specific, the noise $\dot W$ is a centered Gaussian field with covariance 
\begin{align} \label{eq-covariance}
    \bE \left[ \dot W(t,x) \dot W(s,y) \right] = p_{|t-s|}(x-y),
\end{align}
where
\begin{align} \label{eq-def-p}
    p_t(x)= (2\pi t)^{-\frac{1}{2}} \exp \left(-\frac{|x|^2}{2t}\right), \quad t > 0, x \in \bR,
\end{align}
is the heat kernel with Fourier transform
\begin{align} \label{eq-Fourier-p}
    \cF p_t(\xi) = \exp \left( -\dfrac{t|\xi|^2}{2} \right), \quad \xi \in \bR.
\end{align}
The noise with covariance \eqref{eq-covariance} has been studied in connection with directed polymers and stochastic heat equations; see \cite{Shen2021Scaling,Song2025On}.

Our first result establishes existence and uniqueness of the solution to \eqref{eq-HAM}.

\begin{theorem}\label{th:exist}
    The equation \eqref{eq-HAM} admits a unique Skorohod solution in the sense of Definition \ref{def:Skorohod-solution}. Moreover, for every \(1/2<\nu\le1\), there exist constants \(c_\nu,C_\nu>0\) such that for every \(p\ge2\), \(t>0\), and \(x\in\bR\),
\begin{align*}
\|u(t,x)\|_p
\leq C_\nu \exp\left(c_\nu\, p^{\frac{1}{2\nu}} t^{\frac{1}{2}+\frac{5}{4\nu}}\right).
\end{align*}
\end{theorem}

The main goal of the present paper is to investigate the  spatial ergodicity of the solution to \eqref{eq-HAM} and the asymptotic behavior of the centered spatial integral:
\begin{align} \label{eq-def-F_R(t)}
    F_R(t) = \int_{-R}^R \left( u(t,x)-1 \right) \ud x, \qquad \text{as } R\to\infty.
\end{align}
Denote $\sigma_R^2(t)=\operatorname{Var}\left(F_R(t)\right)$. 
One of our objectives is to demonstrate the asymptotic normality,  and we will prove the {\it quantitative central limit theorem} (QCLT):
\begin{equation*}
    \frac{F_R(t)}{\sigma_R(t)} \xrightarrow{d} Z \sim N(0, 1), \quad \text{as } R \to \infty,
\end{equation*}
which can be verified by  the convergence of the total variation distance
\begin{equation*}
    d_{\mathrm{TV}}\left(\frac{F_R(t)}{\sigma_R(t)},Z\right) \to 0, \quad \text{as } R \to \infty.
\end{equation*}
For two real random variables \(X, Y\) with laws \(\mu, \nu\), the total variation distance between \(X, Y\) is defined by
\begin{equation*}
d_{\mathrm{TV}}(X, Y) = \sup_{B\in\mathcal{B}(\R)} |\mu(B) - \nu(B)|,
\end{equation*}
see \cite[Appendix C]{Nourdin2012Normal} for more details. Having established the QCLT, this pointwise-in-time convergence can be extended to a weak convergence of the entire process $\{R^{-1/2} F_R(t): t\ge0\}$ which is the functional central limit theorem (FCLT).

Central limit theorems for spatial averages of solutions to stochastic wave equations have been established for several noise models.
For noise that is white in time, Delgado-Vences, Nualart and Zheng \cite{Delgado2020A} proved QCLT and FCLT in dimension one when the spatial noise is fractional with Hurst index $H\in[1/2,1)$, including space-time white noise at $H=1/2$.
Bola\~nos Guerrero, Nualart and Zheng \cite{Bola2021Averaging} treated dimension two with a Riesz spatial covariance, while Nualart and Zheng \cite{Nualart2022Central} considered dimensions one and two with integrable spatial correlations.
Ebina \cite{Ebina2024Central} proved CLTs in dimension three with integrable or Riesz spatial covariance, and later considered Riesz spatial covariance in dimensions $d\ge4$ \cite{Ebina2025Central}; these works prove convergence in Wasserstein distance and the corresponding FCLT.
For noise that is white in time and fractional in space with $H\in(1/4,1/2)$, Balan, Huang, Wang, Xia and Yuan \cite{Balan2025Gaussian} proved  QCLT and FCLT for the one-dimensional HAM.

For noise that is correlated in time, Balan, Nualart, Quer-Sardanyons and Zheng \cite{Balan2022The} proved  QCLT and FCLT for HAM in dimensions one and two with separable space-time colored Gaussian noise.
For time-independent Gaussian noise, Balan and Yuan \cite{Balan2022Spatial} considered integrable and Riesz spatial covariance kernels in dimensions one and two, as well as spatial white noise in dimension one; they later studied one-dimensional rough fractional noise with $H\in(1/4,1/2)$ in \cite{Balan2024Hyperbolic}.

For CLTs for spatial averages of solutions to stochastic heat equations, see \cite{Balan2023Central,Huang2020A,Huang2020Gaussian,Nualart2022Quantitative,Nualart2020Averaging}. For the heat-kernel covariance \eqref{eq-covariance} considered in this paper, Wang and Yuan \cite{wang2026central} proved  QCLT and FCLT for the spatial integral of the Skorohod solution to the stochastic heat equation.

Define the covariance
\begin{equation}\label{e:de-rho}
    \rho_{t,s}(x-y):=\E\left[(u(t,x)-1)(u(s,y)-1)\right],
\end{equation}
and we can prove that $\rho_{t,s}(x-y)$ is non-negative and depends only on $x-y$ for any fixed $s,t>0$, see \eqref{e:d-o-x-y}.

\begin{theorem}\label{th:main}
    The following assertions hold.
    \begin{enumerate}[(1)]

\item (Spatial ergodicity). For every \(t>0\), the process \(\{u(t,x):x\in\bR\}\) is strictly stationary and ergodic.

\item (Asymptotic covariance). For \(t,s\in(0,\infty)\),
\begin{equation}\label{e:de-kts}
\lim_{R\to\infty}\frac{\bE[F_R(t)F_R(s)]}{R}
=2\int_{\R}\rho_{t,s}(z)\ud z
=:K(t,s).
\end{equation}

\item (QCLT). For any \(t>0\) and \(Z\sim N(0,1)\),
\[
d_{\mathrm{TV}}\left(\frac{F_R(t)}{\sigma_R(t)},Z\right)
\le C_t R^{-1/2},
\]
where $C_t$ is a constant depending on $t$.

\item (FCLT). The process $\left\{R^{-1/2}F_R(t)\right\}_{t\ge0}$ admits a continuous modification that converges in distribution in \(C[0,\infty)\), as \(R\to\infty\), to a zero-mean Gaussian process \(\{\cG(t)\}_{t\ge0}\) with covariance
\begin{equation}\label{e:cova-cG}
    \bE[\cG(t)\cG(s)]=K(t,s).
\end{equation}
    \end{enumerate}
\end{theorem}

Our proofs combine Wiener chaos expansions with Malliavin calculus.
The chaos expansion, hypercontractivity and the formula for the one-dimensional wave kernel give moment bounds for the first and second Malliavin derivatives of the solution at each point, see Theorems \ref{Thm-Du} and \ref{Thm-D2u}. We use the first-order bounds and the Gaussian Poincar\'e inequality to prove spatial ergodicity.
For the QCLT, we use the Malliavin-Stein method and a second-order Poincar\'e inequality \cite{Nourdin2012Normal,Nourdin2009Second}, see Proposition \ref{prop:1.8}.
Using the derivative estimates and the fact that the heat kernel has spatial integral one, we bound the error integral by a constant times $R$.
Together with the linear growth of the variance, this gives the rate $R^{-1/2}$ in total variation distance.
Finally, we prove tightness by moment estimates for time increments in Proposition \ref{prop:tight}, and convergence of finite-dimensional distributions by a multivariate Malliavin-Stein bound in Proposition \ref{prop:conver-FDD}. Together, these give the FCLT.

The rest of the paper is organized as follows. In Section \ref{sec:pre}, we present some preliminaries on Malliavin calculus. Section \ref{se:exist} is dedicated to the proof of Theorem \ref{th:exist}. In Section \ref{se:estimate}, we provide the estimates for Malliavin derivatives of the solution. Section \ref{se:main-proof} contains the proof of Theorem \ref{th:main}. Finally, some technical results are listed in Appendix \ref{app:A}.

{\bf Notation.}  Throughout the paper, we use  $\cF \varphi$ to denote the Fourier transform of $\varphi\in L^1(\R)$ with respect to the spatial variable, i.e.
\begin{equation*}
    \cF \varphi(\xi):=\int_{\R} e^{-ix\xi}\varphi(x)\ud x.
\end{equation*}
We use the convention $\bN=\{1,2,\dots\}$. For $1\le p<\infty$, $\Vert\cdot\Vert_p$  denotes the probability $L^p(\Omega)$-norm. We denote by $c,C$  generic constants  whose values may change in different places.

\section{Preliminaries} \label{sec:pre}


In this section, we provide some facts on Malliavin calculus that will be used below, see \cite{Nourdin2012Normal,Nualart2006TheMalliavin} for more details.

Let $\cH$ be the completion of the space $C_c^\infty([0,\infty) \times \bR)$ of smooth functions with compact support under the inner product
\begin{align} \label{eq-H norm}
    \langle f,g \rangle_{\cH}
    =& \int_{\bR_+^2} \int_{\bR^{2}} f(s,x) g(t,y) p_{|t-s|}(x-y) \ud x \ud y \ud s \ud t \nonumber \\
    =& (2\pi)^{-1} \int_{\bR_+^2 } \int_{\bR} \cF f(s,\cdot) (\xi) \overline{\cF g(t,\cdot) (\xi)} \cF p_{|t-s|}(\xi) \ud\xi \ud s\ud t.
\end{align}
We denote by $\|\cdot\|_{\cH}$ the norm induced by the inner product.

On a complete probability space $(\Omega,\cF, \bP)$, define an isonormal Gaussian process $\{W(g), g \in \cH \}$  with covariance
$$   \bE \left[ W(g) W(h) \right] = \langle g,h \rangle_{\cH},$$
for all $g,h \in \cH$. 
We say that $W(g)$ is the Wiener integral of $g$ with respect to $W$ which is also denoted by
\begin{align*}
    W(g):=\int_{\bR_+}\int_{\bR}g(t,x)W(\ud t,\ud x), \quad g\in\cH.
\end{align*}
In particular, if $g(s,y) = \one_A (s,y)$  where $A$ is of the form $[0,t] \times [0,x]$, we also write  $W(t,x) = W(\one_A)$. The Gaussian noise $\dot W(t,x)$ can be identified  as the generalized derivative $\frac{\partial^{2}}{\partial t \partial x} W(t,x)$. 

Every square-integrable random variable which is measurable with respect to $W$ admits the Wiener chaos expansion:
\begin{equation}\label{e:chaos-ex}
    F=\E[F]+ \sum_{n\ge1} I_n(f_n), \quad \text{for }f_n\in\cH^{\otimes n},
\end{equation}
where $\cH^{\otimes n}$ is the $n$-th tensor product of $\cH$ and
\begin{equation*}
    I_n(f_n)=\int_{\bR_+^n}\int_{\bR^n} f_n(t_1,x_1,\dots,t_n,x_n)W(\ud t_1,\ud x_1)\dots W(\ud t_n,\ud x_n)
\end{equation*}
is the multiple Wiener integral with respect to $W$.
For any $f_n\in\cH^{\otimes n}$ and $g_m\in\cH^{\otimes m}$
\begin{equation}\label{e:infn-imgm}
    \E\left[ I_n(f_n) I_m(g_m) \right]= 
    \begin{cases}
        n! \langle \widetilde{f}_n,\widetilde{g}_m \rangle_{\cH^{\otimes n}}, &\text{if }n=m,\\
        0, &\text{if } n\neq m,
    \end{cases}
\end{equation}
where $\widetilde{f}_n$ is the symmetrization of $f_n$ in variables $(t_i,x_i)$, $i=1,\dots,n$:
\begin{equation*}
    \widetilde{f}_n(t_1,x_1,\dots,t_n,x_n) = \frac{1}{n!} \sum_{\sigma\in \mathcal{S}_n} f_n \left(t_{\sigma(1)}, x_{\sigma(1)}, \dots, t_{\sigma(n)}, x_{\sigma(n)}\right),
\end{equation*}
and $\mathcal{S}_n$ is the set of all permutations of $\{1,\dots,n\}$. If $F$ has the chaos expansion \eqref{e:chaos-ex}, then
\begin{equation*}
    \E[|F|^2]= \sum_{n\ge0} \E[|I_n(f_n)|^2] = \sum_{n\ge0} n! \Vert\widetilde{f}_n \Vert^2_{\cH^{\otimes n}},
\end{equation*}
and in our case, the norm of $\cH^{\otimes n}$ is
\begin{equation}\label{e:norm-cHn}
    \begin{split}
        \Vert f_n \Vert^2_{\cH^{\otimes n}} 
    &=\int_{\bR_+^{2n}}\int_{\bR^{2n}} f_n (\mathbf{t},\mathbf{x})  f_n (\mathbf{s},\mathbf{y}) \prod_{j=1}^n p_{|t_j-s_j|}(x_j-y_j) \ud\mathbf{s}\ud\mathbf{t}\ud\mathbf{x} \ud\mathbf{y}\\
    &=(2\pi)^{-n} \int_{\bR_+^{2n}}\int_{\bR^n} \cF f_n(\mathbf{t},\boldsymbol{\xi}) \overline{\cF f_n(\mathbf{s},\boldsymbol{\xi})} \prod_{j=1}^n \cF p_{|t_j-s_j|}(\xi_j) \ud\boldsymbol{\xi}\ud\mathbf{s}\ud\mathbf{t},
    \end{split}
\end{equation}
where we use the convention that $\ud\mathbf{s}:=\prod_{i=1}^n \ud s_i$ for $\mathbf{s}:=(s_1,\dots,s_n)$ and  similarly for $\mathbf{x}$, $\mathbf{y}$, $\boldsymbol{\xi}$. 
For $p\ge2$ and $F \in \cH_n$, we have the hypercontractivity that 
\begin{equation}\label{e:hyperc}
    \Vert F \Vert_p \le (p-1)^{n/2} \Vert F \Vert_2.
\end{equation}

Now,we introduce Malliavin derivative $D^m$ and divergence operator $\delta^m$.
Let $\mathcal{S}$ be the class of smooth random variables of the form
\begin{equation*}
    F= f(W(\varphi_1),\dots,W(\varphi_n)),
\end{equation*}
where $\varphi_i\in\cH$, $n\ge1$ and $f$ belongs to the space $C_b^\infty(\R^n)$ of bounded $C^\infty$-functions on $\R^n$ whose partial derivatives of all orders are bounded. When $m=1$, the {\em Malliavin derivative} of $F$ is the $\cH$ valued random variable given by
\begin{equation*}
    DF:=\sum_{i=1}^n \frac{\partial f}{\partial x_i}(W(\varphi_1),\dots,W(\varphi_n)) \varphi_i.
\end{equation*}
For a continuously differentiable function $\psi:\R\mapsto\R$ with bounded derivative,
\begin{equation} \label{eq-prelim-D}
    D \psi(F) = \psi'(F) DF.
\end{equation}
And similarly its {\em $m$-th Malliavin derivative} $D^m F$ is the $\cH^{\otimes m}$-valued random variable given by
\begin{equation*}
    D^m F = \sum_{i_1,\dots,i_m=1}^n \frac{\partial^m f}{\partial x_{i_1}\cdots \partial_{x_{i_m}} }(W(\varphi_1),\dots,W(\varphi_n))\varphi_{i_1}\otimes\cdots\otimes \varphi_{i_m}.
\end{equation*}
The operator $D$ can be extended to the space $\D^{m,p}$ with $m\in\N$ and $p\ge1$, which is the closure of $\mathcal{S}$ under the norm 
\begin{equation*}
    \Vert F\Vert_{\D^{m,p}}:= \left(\E[ |F|^p ]+ \E\left[\Vert DF \Vert_{\cH}^p  \right] +\cdots+ \E\left[\Vert D^m F \Vert_{\cH^{\otimes m}}^p \right] \right)^{1/p}.
\end{equation*}
The {\em divergence operator} $\delta^m$ is defined as the adjoint of the operator $D^m$ by the following duality formula:
\begin{equation}\label{e:duality}
  \E[F\delta^m(u)]=\E\left[\langle D^m F,u\rangle_{\cH^{\otimes m}}\right], ~~ F\in \D^{m,2},  u\in \text{Dom}\:\delta^m,
\end{equation}
where $\text{Dom}\:\delta^m$ is the set of $u\in L^2(\Omega,\cH^{\otimes m})$ such that
\begin{equation*}
  \left|\E[\langle D^m F,u\rangle_{\cH^{\otimes m}}]\right|\leq c \Vert F\Vert_2, ~~ \forall F\in \D^{m,2},
\end{equation*}
 where $c$ is some constant depending on $u$. The operator $\delta$ is also called the {\em Skorohod integral}.

 Now let us introduce the Ornstein-Uhlenbeck operator $L$. If $F$ has the chaos expansion \eqref{e:chaos-ex}, we define the {\em Ornstein-Uhlenbeck generator} as
 \begin{equation*}
     LF:=-\sum_{n\ge1} n I_n(f_n),
 \end{equation*}
 provided this series converges in $L^2(\Omega)$. For $F\in L^2(\Omega)$ the statement $F\in \text{Dom}\:L$ is equivalent to $F\in\text{Dom}\: \delta D$ (i.e., $F\in\D^{1,2}$ and $DF\in \text{Dom}\:\delta$), and in this case $LF=-\delta DF$. The pseudo-inverse $L^{-1}$ of $L$ is defined by
 \begin{equation*}
     L^{-1}F = - \sum_{n\ge1} \frac{1}{n} I_n(f_n).
 \end{equation*}

 For $F\in \D^{1,2}$, the Gaussian Poincar\'e inequality is (see \cite[Exercise 2.11.1]{Nourdin2012Normal}  and \cite[(1.2)]{Nourdin2009Second}):
 \begin{equation}\label{e:Poincare}
     \Var(F) \le \E\left[\Vert DF \Vert_{\cH}^2\right],
 \end{equation}
with equality holding if and only if $F-\E[F]$ belongs to the first Wiener chaos.

The following lemma is borrowed from \cite[Lemma 3.2]{Nourdin2009Second} which will be used in the proof of Proposition \ref{prop:1.9}.
\begin{lemma}\label{le:DDFDG}
    Let $F,G\in \D^{2,4}$, then the two random elements $\langle D^2F,DG\rangle_{\cH}$ and $\langle DF,D^2G\rangle_{\cH}$ belong to $L^2(\Omega,\cH)$. Moreover, $\langle DF,DG\rangle_{\cH}\in \D^{1,2}$ and
    \begin{equation*}
        D\langle DF,DG\rangle_{\cH}=\langle D^2F,DG\rangle_{\cH} + \langle DF,D^2G\rangle_{\cH}.
    \end{equation*}
\end{lemma}

The following lemma is borrowed from \cite[Proposition 2.9.3]{Nourdin2012Normal} and \cite[Proposition 6.5.1]{Nualart2018Introduction}  which will be used in the proof of Propositions \ref{prop:1.9} and \ref{prop:conver-FDD}.
\begin{lemma}
    Let $F\in \D^{1,2}$ with $\E[F]=0$. 
    \begin{enumerate}[(i)]
        \item Let \(\{P_t\}_{t\ge 0}\) denote the Ornstein--Uhlenbeck semigroup. Then
        \begin{equation}\label{eq:DLF-Pt}
        -DL^{-1}F=\int_0^\infty e^{-t} P_t DF\ud t.
    \end{equation}

    \item The process $-DL^{-1}F\in \text{Dom}\:\delta$ and
\begin{equation}\label{F=deldl-1f}
    F=\delta(-DL^{-1}F).
\end{equation}
    \end{enumerate}
    
\end{lemma}

\section{Proof of Theorem \ref{th:exist}}\label{se:exist}

In this section, we prove the existence and uniqueness of solution to \eqref{eq-HAM} in Theorem \ref{th:exist}.

The fundamental solution of the wave equation on $\bR_{+} \times \bR$ is
\begin{equation} \label{eq-G}
    G_t(x) = \dfrac{1}{2} \one_{\{|x|<t\}},
\end{equation}
and its spatial Fourier transform is
\begin{align} \label{eq-G-Fourier}
	\cF G_t(\xi) = \int_{\bR}e^{-i\xi x} G_t(x)\ud x = \dfrac{\sin(t|\xi|)}{|\xi|}, \quad t\ge 0.
\end{align}

Let $\mathcal{B}(\R)$ denote the collection of Borel sets of $\R$ with finite Lebesgue measure, and let
\begin{equation*}
    \cF_t = \sigma (W(s,A): 0\le s\le t,\: A\in \mathcal{B}(\R)) \vee \mathcal{N},\quad t\ge0,
\end{equation*}
be the natural filtration augmented by the $\sigma$-field $\mathcal{N}$ generated by all $P$-null sets.

\begin{definition}\label{def:Skorohod-solution}
An $\cF_t$-adapted random field $u=\{u(t,x);t\geq 0,x \in \bR\}$ is a mild Skorohod solution to equation \eqref{eq-HAM} if $\E[|u(t,x)|^2]<\infty$ and it satisfies the following integral equation:
\begin{align} \label{eq-solution}
    u(t,x) = 1 + \int_0^t \int_{\bR} G_{t-s}(x-y)u(s,y)W(\ud s,\ud y),
\end{align}
where the $W(\ud s,\ud y)$ corresponds to the divergence operator $\delta$ (or Skorohod integral) defined in Section \ref{sec:pre}. 
\end{definition}

It is known that, if it exists, the solution to equation \eqref{eq-HAM} has the Wiener chaos expansion:
\begin{equation} \label{eq-series-u}
	u(t,x)=1+\sum_{n\geq 1} I_n(f_n(\cdot;t,x)),
\end{equation}
where the kernel $f_n(\cdot;t,x)$ is given by:
\begin{equation} \label{eq-def-f_n}
	f_n(\mathbf{t},\mathbf{x};t,x)=f_n(t_1,x_1,\ldots,t_n,x_n;t,x)
    =\prod_{j=1}^{n} G_{t_{j+1}-t_j}(x_{j+1}-x_j) \one_{\{0<t_1<\ldots<t_n<t\}},
\end{equation}
with the convention that $x_{n+1} = x$ and $t_{n+1}=t$.
In this case,
\begin{equation} \label{eq-seiesr-u-L2}
	\bE|u(t,x)|^2
	= 1 + \sum_{n\geq 1} n! \|\widetilde{f}_n(\cdot;t,x)\|_{\cH^{\otimes n}}^2.
\end{equation}
In fact, the solution exists if and only if the series \eqref{eq-series-u} converges in $L^2(\Omega)$, i.e. the series \eqref{eq-seiesr-u-L2} converges. In this case, the solution is unique.

\begin{proof}[Proof of Theorem \ref{th:exist}]
By \eqref{eq-def-f_n} and the change of variables $y_j = x_{j+1}-x_j$, we have
\begin{align*}
    & \cF f_n(\mathbf{t},\cdot;t,x) (\boldsymbol\xi) \\
    &= \int_{\bR^n} e^{-i \sum_{j=1}^n x_j \xi_j}\prod_{j=1}^n G_{t_{j+1}-t_j}(x_{j+1}-x_j) \ud \mathbf{x} \: \one_{\Delta_n(t)}(\mathbf{t}) \\
    &= \int_{\bR^n} e^{-i \sum_{j=1}^n (x-y_n-\ldots-y_j) \xi_j} \prod_{j=1}^n G_{t_{j+1}-t_j}(y_j) \ud \mathbf{y} \one_{\Delta_n(t)}(\mathbf{t})  \\
    &= e^{-i x  \sum_{j=1}^n \xi_j} \one_{\Delta_n(t)}(\mathbf{t})  \prod_{j=1}^n \int_{\bR} e^{iy_j  (\xi_1+\ldots+\xi_j)} G_{t_{j+1}-t_j}(y_j) \ud y_j \\
    &= e^{-i x \sum_{j=1}^n \xi_j} \one_{\Delta_n(t)}(\mathbf{t})  \prod_{j=1}^n \cF G_{t_{j+1}-t_j}(\xi_1+\ldots+\xi_j),
\end{align*}
where 
\begin{equation}\label{e:de-delta-nt}
    \Delta_n(t)=\{(t_1,\ldots,t_n):0<t_1<\cdots<t_n<t\}
\end{equation}
and we use the convention that $\ud\mathbf{x}:=\prod_{i=1}^{n}\ud x_i$ and similarly for  $\ud\mathbf{y}$, $\ud\mathbf{t}$, $\ud\mathbf{s}$, and $\ud\boldsymbol\xi$ below.
For any permutation $\sigma \in \mathcal{S}_n$, we introduce the notation
\begin{align*}
    f_n^{\sigma} (\mathbf{t},\mathbf{x};t,x)
    = f_n \left( t_{\sigma(1)},x_{\sigma(1)}, \ldots, t_{\sigma(n)},x_{\sigma(n)};t,x\right).
\end{align*}
Then
\begin{align} \label{eq-Fourier-fn-sigma}
    & \cF f_n^\sigma (\mathbf{t},\cdot;t,x) (\boldsymbol\xi) \nonumber \\
    &= e^{-i x \cdot \sum_{j=1}^n \xi_j} \one_{\{0<t_{\sigma(1)}<\ldots<t_{\sigma(n)}<t\}} \prod_{j=1}^n \cF G_{t_{\sigma(j+1)}-t_{\sigma(j)}} \left(\xi_{\sigma(1)}+\ldots+\xi_{\sigma(j)}\right),
\end{align}
with the convention $t_{\sigma(n+1)} = t$.
Hence, for any permutation $\sigma \in \mathcal{S}_n$, by \eqref{eq-H norm} and \eqref{eq-Fourier-fn-sigma}, we have
\begin{align*}
    &\left\| f_n^\sigma(\cdot;t,x) \right\|_{\cH^{\otimes n}}^2 
=\frac{1}{(2\pi)^n} \int_{\bR_+^{2n}} \int_{\bR^n} \cF f_n^\sigma (\mathbf{t},\cdot;t,x) (\boldsymbol\xi) \overline{\cF f_n^\sigma(\mathbf{s},\cdot;t,x) (\boldsymbol\xi)}  \prod_{j=1}^n \cF p_{|t_j-s_j|}(\xi_j) \ud \boldsymbol\xi \ud \mathbf{t} \ud\mathbf{s} \nonumber \\
    &=\frac{1}{(2\pi)^n} \int_{\Delta_n(t)^2} \ud \mathbf{t} \ud \mathbf{s} \int_{\bR^n} \prod_{j=1}^n \cF p_{|t_j-s_j|}(\xi_j) \cF G_{t_{j+1}-t_j}(\xi_1+\ldots+\xi_j) \cF G_{s_{j+1}-s_j}(\xi_1+\ldots+\xi_j) \ud \boldsymbol\xi,
\end{align*}
where we use the convention that $s_{n+1} = t$ here.
The Cauchy--Schwarz inequality gives
\begin{align*}
    \left\| f_n^\sigma(\cdot;t,x) \right\|_{\cH^{\otimes n}}^2 
&\le \frac{1}{(2\pi)^n} \int_{\Delta_n(t)^2} \ud \mathbf{t} \ud \mathbf{s} \bigg(\int_{\R^n} \prod_{j=1}^n \left[|\cF G_{t_{j+1}-t_j}(\xi_1+\ldots+\xi_j)|^2 e^{-|t_j-s_j|\xi_j^2/2}\right] \ud \boldsymbol\xi \bigg)^{1/2}\\
&\qquad \times \bigg(\int_{\R^n} \prod_{j=1}^n \left[|\cF G_{s_{j+1}-s_j}(\xi_1+\ldots+\xi_j)|^2 e^{-|t_j-s_j|\xi_j^2/2}\right] \ud \boldsymbol\xi \bigg)^{1/2}\\
&\le \frac{1}{(2\pi)^n} \int_{\Delta_n(t)^2} \ud \mathbf{t} \ud \mathbf{s} \bigg(\prod_{j=1}^n \int_{\R} |\cF G_{t_{j+1}-t_j}(\xi)|^2 e^{-|t_j-s_j|\xi^2/2} \ud \xi \bigg)^{1/2}\\
&\qquad \times \bigg(\prod_{j=1}^n \int_{\R}  |\cF G_{s_{j+1}-s_j}(\xi)|^2 e^{-|t_j-s_j|\xi^2/2} \ud \xi \bigg)^{1/2},
\end{align*}
where we used Lemma \ref{Lem-max} in the inequality.

For $\nu \in [0,1]$ that will be determined later, we apply the inequality
\begin{align*}
    |\cF G_t(\xi)| =\dfrac{\sin(t|\xi|)}{|\xi|}\le t^\nu |\xi|^{-1+\nu}, \quad t \ge 0,
\end{align*}
and the change of variable to obtain that
\begin{align} \label{ineq-norm-f_n-2}
    &\left\| f_n^\sigma(\cdot;t,x) \right\|_{\cH^{\otimes n}}^2 \nonumber \\
    &\le \frac{1}{(2\pi)^n} \int_{\Delta_n(t)^2} \ud \mathbf{t} \ud \mathbf{s} \prod_{j=1}^n (t_{j+1}-t_j)^\nu (s_{j+1}-s_j)^\nu |t_j-s_j|^{1/2-\nu}  \times  \bigg(\int_{\bR}|\xi|^{2\nu-2}e^{-\xi^2/2}\ud\xi\bigg)^n.
\end{align}
For the integral with respect to $\ud\xi$, when $\nu>1/2$, we have
\begin{align} \label{eq-int-dxi-1}
    \int_{\bR}|\xi|^{2\nu-2}e^{-\xi^2/2}\ud\xi
    = C_{\nu} < \infty,
\end{align}
where $C_{\nu}$ is a positive constant depending only on $\nu$.
Using the AM–GM inequality
\begin{equation}\label{e:ineq-ex}
    \prod_{j=1}^m x_j \le \left(\frac{\sum_{j=1}^m x_j}{m}\right)^m,\quad \text{for any $m \in \bN$ and $x_1,\ldots,x_m \ge 0$,}
\end{equation}
we obtain that
\begin{align} \label{ineq-norm-f_n-3}
    &\int_{\Delta_n(t)^2} \ud \mathbf{t} \ud \mathbf{s} \prod_{j=1}^n (t_{j+1}-t_j)^\nu (s_{j+1}-s_j)^\nu |t_j-s_j|^{1/2-\nu} \nonumber \\
    &\le \int_{\Delta_n(t)^2} \ud \mathbf{t} \ud \mathbf{s} \left( \dfrac{\sum_{j=1}^n (t_{j+1}-t_j) + \sum_{j=1}^n (s_{j+1}-s_j)}{2n} \right)^{2\nu n} \times \prod_{j=1}^n |t_j-s_j|^{1/2-\nu} \nonumber \\
    &\le t^{2\nu n} n^{-2\nu n} \int_{\Delta_n(t)^2} \prod_{j=1}^n |t_j-s_j|^{1/2-\nu} \ud\mathbf{t} \ud\mathbf{s} \nonumber \\
    &\le t^{2\nu n} n^{-2\nu n} \int_{\Delta_n(t)} \ud\mathbf{t}  \int_{-t \le r_1,\ldots,r_j\le t}  \prod_{j=1}^n |r_j|^{1/2-\nu}  \ud\mathbf{r}   \nonumber \\
    &= t^{(\nu+5/2)n} n^{-2\nu n} (n!)^{-1} \left( \int_{-1}^1 |r|^{1/2-\nu} \ud r \right)^n,
\end{align}
where we have used the change of variables formula $r_j = t_j-s_j$ in the third inequality and $r_j = tr$ in the last equality.
We remark that the quantity $\int_{-1}^1 |r|^{1/2-\nu} \ud r$ is a positive constant depending only on $\nu$ when $\nu<3/2$.

Plugging \eqref{eq-int-dxi-1} and \eqref{ineq-norm-f_n-3} into \eqref{ineq-norm-f_n-2}, we get
\begin{align} \label{ineq-norm-f_n-4}
    \left\| f_n^\sigma(\cdot;t,x) \right\|_{\cH^{\otimes n}}^2
    \le \frac{C_{\nu}^n}{(2\pi)^n} \dfrac{t^{(\nu+5/2)n}}{n!n^{2\nu n}}.
\end{align}
Applying the Cauchy-Schwarz inequality twice and \eqref{ineq-norm-f_n-4}, we see that
\begin{align} \label{eq-norm-f_n-sigma-3}
    &\|\widetilde{f}_n(\cdot;t,x)\|_{\cH^{\otimes n}}^2
    = \dfrac{1}{(n!)^2} \sum_{\sigma,\tau \in \mathcal{S}_n} \langle f_n^\sigma(\cdot;t,x), f_n^\tau(\cdot;t,x) \rangle_{\cH^{\otimes n}} \nonumber \\
    &\le \dfrac{1}{(n!)^2} \bigg( \sum_{\sigma \in \mathcal{S}_n} \left\| f_n^\sigma(\cdot;t,x) \right\|_{\cH^{\otimes n}} \bigg)^2
    \le \dfrac{1}{n!} \sum_{\sigma \in \mathcal{S}_n} \left\| f_n^\sigma(\cdot;t,x) \right\|_{\cH^{\otimes n}}^2 
    \le \frac{C_{\nu}^n}{(2\pi)^n} \dfrac{t^{(\nu+5/2)n}}{n!n^{2\nu n}}.
\end{align}
Using Minkowski inequality, hypercontractivity property \eqref{e:hyperc} and \eqref{eq-norm-f_n-sigma-3}, we obtain
\begin{align*} 
	\|u(t,x)\|_p
    \le& \sum_{n \geq 0} (p-1)^{n/2}
	\|I_n(f_n(\cdot;t,x))\|_2
    = \sum_{n \geq 0} (p-1)^{n/2} (n!)^{1/2}
	\|\widetilde{f_n}(\cdot;t,x)\|_{\cH^{\otimes n}} \nonumber \\
	\le& \sum_{n\geq 0} (p-1)^{n/2} \frac{C_{\nu}^{n/2}}{(2\pi)^{n/2}} \dfrac{t^{\frac{1}{2}(\nu+5/2)n}}{n^{\nu n}}.
\end{align*}
Using Stirling formula and Lemma \ref{le:up-exp} with $\nu>0$, we have
\begin{equation*} 
    \|u(t,x)\|_p \le \sum_{n\geq 0}  \hat{C}_{\nu}^{n} \dfrac{p^{n/2} t^{(\nu+5/2)n/2} }{(n!)^\nu} \le C \exp\left(c\: p^\frac{1}{2\nu} t^{\frac{1}{2}+\frac{5}{4\nu}}\right)
    < \infty.
\end{equation*}
In order that the above upper bound is valid, we require that $1/2<\nu\le 1$.
This completes the proof.
\end{proof}

\section{Estimate of Malliavin derivatives}\label{se:estimate}

In this section, we estimate the first and second Malliavin derivatives of $u(t,x)$ in Theorems \ref{Thm-Du} and \ref{Thm-D2u} respectively.

For $0<s<t$ and $z \in \bR$, the first Malliavin derivative is given by
\begin{align} \label{eq-Du}
    D_{(s,z)} u(t,x)
    = \sum_{n \ge 1} n I_{n-1} \left( \widetilde{f}_n(\cdot;s,z,t,x) \right),
\end{align}
where
\begin{align} \label{eq-def-tilde f-Du}
    \widetilde{f}_n(\cdot;s,z,t,x)
    = \dfrac{1}{n} \sum_{j=1}^n \widetilde{h}_j^{(n)}(\cdot;s,z,t,x).
\end{align}
Here, $\widetilde{h}_j^{(n)}(\cdot;s,z,t,x)$ is the symmetrization of
\begin{equation}\label{eq-def-h-Du}
   \begin{split}
       h_j^{(n)}(\mathbf{t},\mathbf{x};s,z,t,x)
       &=h_j^{(n)}(t_1,x_1,\ldots,t_{n-1},x_{n-1};s,z,t,x)\\
    &=f_{j-1}(\mathbf{t},\mathbf{x};s,z) g^{(n)}_{n-j}(\mathbf{t},\mathbf{x};s,z,t,x),
   \end{split}
\end{equation}
where $f_{j-1}(\mathbf{t},\mathbf{x};s,z)$ is given in \eqref{eq-def-f_n}, and
\begin{align} \label{eq-def-g}
    &g_k^{(n)}(\mathbf{t},\mathbf{x};s,z,t,x)= g_k^{(n)}(t_{n-k},x_{n-k},\ldots,t_{n-1},x_{n-1};s,z,t,x) \nonumber \\
    &= G_{t-t_{n-1}}(x-x_{n-1}) G_{t_{n-1}-t_{n-2}}(x_{n-1}-x_{n-2}) \ldots G_{t_{n-k+1}-t_{n-k}}(x_{n-k+1}-x_{n-k}) \nonumber\\
    & \quad \times G_{t_{n-k}-s}(x_{n-k}-z) \one_{\{s<t_{n-k}<\ldots<t_{n-1}<t\}}.
\end{align}
The second Malliavin derivative can be expressed in a similar way. More precisely, for $0<r<s<t$ and $w,z,x \in \bR$, we have
\begin{align} \label{eq-D2u}
    D^2_{(r,w),(s,z)} u(t,x)
    = \sum_{n \ge 2} n(n-1) I_{n-2} \left( \widetilde{f}_n(\cdot;r,w,s,z,t,x) \right),
\end{align}
with
\begin{align} \label{eq-def-tilde f-D2u}
    \widetilde{f}_n(\cdot;r,w,s,z,t,x)
    = \dfrac{1}{n(n-1)} \sum_{1\le i<j \le n} \widetilde{h}_{ij}^{(n)}(\cdot;r,w,s,z,t,x)
\end{align}
where $\widetilde{h}_{ij}^{(n)}(\cdot;r,w,s,z,t,x)$ is the symmetrization of
\begin{align} \label{eq-def-h-D2u}
    &h_{ij}^{(n)}(\mathbf{t},\mathbf{x};r,w,s,z,t,x)=h_{ij}^{(n)}(t_1,x_1,\ldots,t_{n-2},x_{n-2};r,w,s,z,t,x) \nonumber \\
    =& f_n(t_1,x_1,\ldots,t_{i-1},x_{i-1},r,w,t_i,x_i,\ldots,t_{j-2},x_{j-2},s,z,t_{j-1},x_{j-1},\ldots,t_{n-2},x_{n-2}) \nonumber \\
    =&f_{i-1}(t_1,x_1,\ldots,t_{i-1},x_{i-1};r,w) g_{j-i-1}(t_i,x_i,\ldots,t_{j-2},x_{j-2};r,w,s,z)\nonumber\\ 
    &\times g_{n-j}(t_{j-1},x_{j-1},\ldots,t_{n-2},x_{n-2};s,z,t,x).
\end{align}

In order to estimate the Malliavin derivatives, we need the following estimate of the function $g_k$ \eqref{eq-def-g}.

\begin{lemma} \label{Lem-g}
Recall that $f_k$ and $g_k$ are given by \eqref{eq-def-f_n} and \eqref{eq-def-g}, respectively. For $k \in \bN$, for all $t_1,\ldots,t_k,s,t \in \bR_+$ and $x_1,\ldots,x_k,z,x \in \bR$, we have
\begin{align*}
    g_k(\mathbf{t},\mathbf{x};s,z,t,x)
    \le G_{t-s}(x-z) f_k(\mathbf{t},\mathbf{x};t,x).
\end{align*}
\end{lemma}

\begin{proof}
Recall that $G$ is given by \eqref{eq-G}. By \eqref{eq-def-g}, we have
\begin{align*}
    & g_k(\mathbf{t},\mathbf{x};s,z,t,x) \\
    &= \dfrac{1}{2^{k+1}} \one_{\{|x-x_k|<t-t_k\}} \one_{\{|x_k-x_{k-1}|<t_k-t_{k-1}\}} \ldots \one_{\{|x_2-x_1|<t_2-t_1\}} \one_{\{|x_1-z|<t_1-s\}} \one_{\{s<t_1<\ldots<t_k<t\}}.
\end{align*}
Observe that for all $s<t_1<\ldots<t_k<t$, it holds that
\begin{align*}
    &\{|x-x_k|<t-t_k\} \cap \{|x_k-x_{k-1}|<t_k-t_{k-1}\} \cap \ldots \cap \{|x_2-x_1|<t_2-t_1\}\\
    & \cap \{|x_1-z|<t_1-s\} \subseteq \{|x-z| < t-s\}.
\end{align*}
Thus,
\begin{align*}
    & g_k(\mathbf{t},\mathbf{x};s,z,t,x) 
    = \dfrac{1}{2^{k+1}} \one_{\{|x-z| < t-s\}} \one_{\{|x-x_k|<t-t_k\}} \one_{\{|x_k-x_{k-1}|<t_k-t_{k-1}\}} \ldots \one_{\{|x_2-x_1|<t_2-t_1\}}\\
    &\qquad \times \one_{\{|x_1-z|<t_1-s\}} \one_{\{s<t_1<\ldots<t_k<t\}} \\
    &\le \dfrac{1}{2^{k+1}} \one_{\{|x-z| < t-s\}} \one_{\{|x-x_k|<t-t_k\}} \one_{\{|x_k-x_{k-1}|<t_k-t_{k-1}\}} \ldots \one_{\{|x_2-x_1|<t_2-t_1\}} \one_{\{0<t_1<\ldots<t_k<t\}} \\
    &= G_{t-s}(x-z) G_{t-t_k}(x-x_k) G_{t_k-t_{k-1}}(x_k-x_{k-1}) \ldots G_{t_2-t_1}(x_2-x_1) \one_{\{0<t_1<\ldots<t_k<t\}}\\
    &=G_{t-s}(x-z) f_k(\mathbf{t},\mathbf{x};t,x). 
\end{align*}
The proof is complete.
\end{proof}

The following theorem concerns the first-order Malliavin derivative.

\begin{theorem} \label{Thm-Du}
For any $0<s<t$, $z,x \in \bR$ and $p \ge 2$, we have
\begin{align*}
    \left\| D_{(s,z)} u(t,x) \right\|_p
    \le  C \exp\left(c\:p^{1/2} t^{7/4}\right) G_{t-s}(x-z).
\end{align*}
\end{theorem}

\begin{proof}
We first consider the case $p=2$.
By \eqref{eq-Du} and \eqref{eq-def-tilde f-Du}, we have
\begin{align} \label{ineq-Du}
    \left\| D_{(s,z)} u(t,x) \right\|_2^2
    =& \bigg\| \sum_{n \ge 1} n I_{n-1} \bigg( \dfrac{1}{n} \sum_{j=1}^n \widetilde{h}_j^{(n)}(\cdot;s,z,t,x) \bigg) \bigg\|_2^2
    = \sum_{n \ge 1} \bigg\| \sum_{j=1}^n I_{n-1} \left( \widetilde{h}_j^{(n)}(\cdot;s,z,t,x) \right) \bigg\|_2^2 \nonumber \\
    =& \sum_{n \ge 1} \bigg\| \sum_{j=1}^n I_{n-1} \bigg( \dfrac{1}{(n-1)!} \sum_{\sigma \in \mathcal{S}_{n-1}} h_{j}^{(n),\sigma}(\cdot;s,z,t,x) \bigg) \bigg\|_2^2 \nonumber \\
    \le& \sum_{n \ge 1} \dfrac{n}{(n-1)!} \sum_{j=1}^n \sum_{\sigma \in \mathcal{S}_{n-1}} \left\| I_{n-1} \left( h_{j}^{(n),\sigma}(\cdot;s,z,t,x) \right) \right\|_2^2 \nonumber \\
    \le& \sum_{n \ge 1} n \sum_{j=1}^n \sum_{\sigma \in \mathcal{S}_{n-1}} \left\| h_{j}^{(n),\sigma} (\cdot;s,z,t,x) \right\|_{\cH^{\otimes n-1}}^2,
\end{align}
where we use the orthogonality of the chaos spaces in the second equality, the Cauchy-Schwarz inequality in the third line.
Noting that $p_t(x)$ is non-negative, by Lemma \ref{Lem-g} and \eqref{eq-def-h-Du}, for any $\sigma \in \mathcal{S}_{n-1}$, we have
\begin{align*}
    & \left\| h_{j}^{(n),\sigma} (\cdot;s,z,t,x) \right\|_{\cH^{\otimes (n-1)}}^2 \\
    =& \int_{\bR_+^{2n-2}} \ud \mathbf{t} \ud\mathbf{s} \int_{\bR^{2n-2}} h_j^{(n)}(t_{\sigma(1)},x_{\sigma(1)},\ldots,t_{\sigma(n-1)},x_{\sigma(n-1)};s,z,t,x) \\
    & \times h_j^{(n)}(s_{\sigma(1)},y_{\sigma(1)},\ldots,s_{\sigma(n-1)},y_{\sigma(n-1)};s,z,t,x) \prod_{j=1}^{n-1} p_{|t_j-s_j|}(x_j-y_j) \ud\mathbf{x} \ud\mathbf{y}\\
    =& \int_{\bR_+^{2n-2}} \ud \mathbf{t} \ud\mathbf{s} \int_{\bR^{2n-2}} h_j^{(n)}(t_1,x_1,\ldots,t_{n-1},x_{n-1};s,z,t,x) \\
    & \times h_j^{(n)}(s_1,y_1,\ldots,s_{n-1},y_{n-1};s,z,t,x) \prod_{j=1}^{n-1} p_{|t_j-s_j|}(x_j-y_j) \ud\mathbf{x} \ud\mathbf{y} \\
    =& \int_{\bR_+^{2n-2}} \ud \mathbf{t} \ud\mathbf{s} \int_{\bR^{2n-2}} f_{j-1}(t_1,x_1,\ldots,t_{j-1},x_{j-1};s,z) f_{j-1}(s_1,y_1,\ldots,s_{j-1},y_{j-1};s,z) \\
    & \times g_{n-j}(t_j,x_j,\ldots,t_{n-1},x_{n-1};s,z,t,x) g_{n-j}(s_j,y_j,\ldots,s_{n-1},y_{n-1};s,z,t,x) \\
    & \times \prod_{j=1}^{n-1} p_{|t_j-s_j|}(x_j-y_j) \ud\mathbf{x} \ud\mathbf{y} \\
    \le& G^2_{t-s}(x-z) \int_{\bR_+^{2n-2}} \ud \mathbf{t} \ud\mathbf{s} \int_{\bR^{2n-2}}\prod_{j=1}^{n-1} p_{|t_j-s_j|}(x_j-y_j) \ud\mathbf{x} \ud\mathbf{y}   \\
    & \times f_{j-1}(t_1,x_1,\ldots,t_{j-1},x_{j-1};s,z) f_{j-1}(s_1,y_1,\ldots,s_{j-1},y_{j-1};s,z)  \\
    & \times f_{n-j}(t_j,x_j,\ldots,t_{n-1},x_{n-1};t,x) f_{n-j}(s_j,y_j,\ldots,s_{n-1},y_{n-1};t,x) \\
    =& G^2_{t-s}(x-z) \left\| f_{j-1}(\cdot;s,z) \right\|_{\cH^{\otimes j-1}}^2 \left\| f_{n-j}(\cdot;t,x) \right\|_{\cH^{\otimes n-j}}^2,
\end{align*}
where we use the change of variables formula in the second equality.
Now for $t>s>0$, we apply \eqref{ineq-norm-f_n-4} to obtain
\begin{align} \label{ineq-h}
    \left\| h_{j}^{(n),\sigma} (\cdot;s,z,t,x) \right\|_{\cH^{\otimes (n-1)}}^2
    \le& G^2_{t-s}(x-z) \dfrac{C^{j-1} s^{(7/2)(j-1)}}{(j-1)^{2(j-1)} (j-1)!} \dfrac{C^{n-j} t^{(7/2)(n-j)}}{(n-j)^{2(n-j)} (n-j)!} \nonumber \\
    \le& G^2_{t-s}(x-z) \dfrac{C^{n-1} t^{(7/2)(n-1)}}{(n-j)^{2(n-j)} (n-j)!(j-1)^{2(j-1)} (j-1)!}.
\end{align}
Substituting \eqref{ineq-h} into \eqref{ineq-Du}, we have
\begin{align*}
    \left\| D_{(s,z)} u(t,x) \right\|_2^2
    \le& G^2_{t-s}(x-z) \sum_{n \ge 1} n \sum_{j=1}^n \sum_{\sigma \in \mathcal{S}_{n-1}} \dfrac{C^{n-1} t^{(7/2)(n-1)}}{(n-j)^{2(n-j)} (n-j)!(j-1)^{2(j-1)} (j-1)!} \\
    =& G^2_{t-s}(x-z) \sum_{n \ge 1} n \sum_{j=1}^n \dfrac{C^{n-1} (n-1)! t^{(7/2)(n-1)}}{(n-j)^{2(n-j)} (n-j)!(j-1)^{2(j-1)} (j-1)!} \\
    \le& G^2_{t-s}(x-z) \sum_{n \ge 1} n \sum_{j=1}^n \dfrac{C^{n-1} t^{(7/2)(n-1)}}{(n-j)^{2(n-j)} (j-1)^{2(j-1)}},
\end{align*}
where we use the combinatorial inequality $\frac{(n-1)!}{(j-1)!(n-j)!} \le 2^{n-1}$ in the last step. By the Stirling formula and Lemma \ref{le:up-exp}, we have
\begin{align*}
    \left\| D_{(s,z)} u(t,x) \right\|_2
    &\le  G_{t-s}(x-z) \sum_{n \ge 1} \sqrt{n} \frac{C^{n-1}  t^{(7/4)(n-1)}}{(n-1)!}
    \le C \exp\left(c\:t^{7/4}\right) G_{t-s}(x-z).
\end{align*}

For the case $p>2$, we can apply Minkowski inequality, \eqref{e:hyperc} and \eqref{ineq-Du} to see that
\begin{align*}
    \left\| D_{(s,z)} u(t,x) \right\|_p &\le \sum_{n\ge1}(p-1)^{(n-1)/2} \bigg\| \sum_{j=1}^n I_{n-1} \left( \widetilde{h}_j^{(n)}(\cdot;s,z,t,x) \right) \bigg\|_2\\
    &\le\sum_{n\ge1}(p-1)^{(n-1)/2} \bigg( n \sum_{j=1}^n \sum_{\sigma \in \mathcal{S}_{n-1}} \left\| h_{j}^{(n),\sigma} (\cdot;s,z,t,x) \right\|_{\cH^{\otimes n-1}}^2\bigg)^{1/2}.
\end{align*}
Plugging \eqref{ineq-h} into the above estimate and a similar calculation yields that
\begin{align*}
    &\left\| D_{(s,z)} u(t,x) \right\|_p \\
    &\le G_{t-s}(x-z) \sum_{n\ge1} p^{(n-1)/2} n^{1/2}\frac{C^{n-1}  t^{(7/4)(n-1)}}{(n-1)!}\le C \exp\left(c\:p^{1/2} t^{7/4}\right) G_{t-s}(x-z).
\end{align*}
This completes the proof.
\end{proof}

The following theorem provides an estimate for the second-order Malliavin derivative.

\begin{theorem} \label{Thm-D2u}
For any $0<r<s<t$, $w,z,x \in \bR$ and $p \ge 2$, we have
\begin{align*}
    \left\| D^2_{(r,w),(s,z)} u(t,x) \right\|_p
    \le C\exp\left(c\,  p^{1/2}t^{7/4}\right) G_{t-s}(x-z) G_{s-r}(z-w).
\end{align*}
\end{theorem}

\begin{proof}
We first consider the case $p=2$.
Using \eqref{eq-D2u} and \eqref{eq-def-tilde f-D2u}, we have
\begin{align} \label{eq-norm-D2u}
     \left\| D^2_{(r,w),(s,z)} u(t,x) \right\|_2^2
    &= \bigg\| \sum_{n \ge 2} I_{n-2} \bigg( \sum_{1\le i<j \le n} \dfrac{1}{(n-2)!} \sum_{\sigma \in \mathcal{S}_{n-2}} h_{ij}^{(n),\sigma} (\cdot;r,w,s,z,t,x) \bigg) \bigg\|_2^2 \nonumber \\
    &\le \sum_{n \ge 2} \dfrac{n(n-1)}{(n-2)!} \sum_{1\le i<j \le n} \sum_{\sigma \in \mathcal{S}_{n-2}} \left\| I_{n-2} \left( h_{ij}^{(n),\sigma}(\cdot;r,w,s,z,t,x) \right) \right\|_2^2 \nonumber \\
    &\le \sum_{n \ge 2} n(n-1) \sum_{1\le i<j \le n} \sum_{\sigma \in \mathcal{S}_{n-2}} \left\| h_{ij}^{(n),\sigma} (\cdot;r,w,s,z,t,x) \right\|_{\cH^{\otimes n-2}}^2,
\end{align}
where we use the orthogonality of the chaos space and the Cauchy-Schwarz inequality in the second line.
For any $1 \le i<j \le n$ and $\sigma \in \mathcal{S}_{n-2}$, using the change of variables formula, we can obtain
\begin{align*}
    &\left\| h_{ij}^{(n),\sigma} (\cdot;r,w,s,z,t,x) \right\|_{\cH^{\otimes n-2}}^2 \\
    &= \int_{\bR_+^{2n-4}} \ud\mathbf{t}\ud\mathbf{s} \int_{\bR^{2n-4}} h_{ij}^{(n)}(\mathbf{t},\mathbf{x};r,w,s,z,t,x)  h_{ij}^{(n)}(\mathbf{s},\mathbf{y};r,w,s,z,t,x) \prod_{j=1}^{n-2} p_{|t_j-s_j|}(x_j-y_j) \ud\mathbf{x}\ud\mathbf{y}.
\end{align*}
By \eqref{eq-def-h-D2u} and Lemma \ref{Lem-g} together with the fact that $p_t(x)\ge0$, we have
\begin{align*}
    &\left\| h_{ij}^{(n),\sigma} (\cdot;r,w,s,z,t,x) \right\|_{\cH^{\otimes n-2}}^2 \\
    =& \int_{\bR_+^{2n-4}} \ud\mathbf{t}\ud\mathbf{s} \int_{\bR^{2n-4}} f_{i-1}(\mathbf{t},\mathbf{x};r,w) f_{i-1}(\mathbf{s},\mathbf{y};r,w) \\
    & \times g_{j-i-1}(t_i,x_i,\ldots,t_{j-2},x_{j-2};r,w,s,z) g_{j-i-1}(s_i,y_i,\ldots,s_{j-2},y_{j-2};r,w,s,z) \\
    & \times g_{n-j}(t_{j-1},x_{j-1},\ldots,t_{n-2},x_{n-2};s,z,t,x) g_{n-j}(s_{j-1},y_{j-1},\ldots,s_{n-2},y_{n-2};s,z,t,x) \\
    & \times \prod_{j=1}^{n-2} p_{|t_j-s_j|}(x_j-y_j) \ud\mathbf{x}\ud\mathbf{y} \\
    \le& G_{t-s}^2(x-z) G_{s-r}^2(z-w) \int_{\bR_+^{2n-4}} \ud\mathbf{t}\ud\mathbf{s} \int_{\bR^{2n-4}} \prod_{j=1}^{n-2} p_{|t_j-s_j|}(x_j-y_j) \ud\mathbf{x}\ud\mathbf{y} \\
    & \times f_{i-1}(t_1,x_1,\ldots,t_{i-1},x_{i-1};r,w) f_{i-1}(\mathbf{s},\mathbf{y};r,w) \\
    & \times f_{j-i-1}(t_i,x_i,\ldots,t_{j-2},x_{j-2};s,z) f_{j-i-1}(s_i,y_i,\ldots,s_{j-2},y_{j-2};s,z) \\
    & \times f_{n-j}(t_{j-1},x_{j-1},\ldots,t_{n-2},x_{n-2};t,x) f_{n-j}(s_{j-1},y_{j-1},\ldots,s_{n-2},y_{n-2};t,x) \\
    =& G_{t-s}^2(x-z) G_{s-r}^2(z-w) \left\| f_{i-1}(\cdot;r,w) \right\|_{\cH^{\otimes i-1}}^2 \left\| f_{j-i-1}(\cdot;s,z) \right\|_{\cH^{\otimes j-i-1}}^2 \left\| f_{n-j}(\cdot;t,x) \right\|_{\cH^{\otimes n-j}}^2.
\end{align*}
Then for $0<r<s<t$, we apply \eqref{ineq-norm-f_n-4} to obtain
\begin{align} \label{ineq-D2u-||h||}
    & \left\| h_{ij}^{(n),\sigma} (\cdot;r,w,s,z,t,x) \right\|_{\cH^{\otimes (n-2)}}^2 \le G_{t-s}^2(x-z) G_{s-r}^2(z-w) \nonumber \\
    & \qquad \times \dfrac{C^{n-2} t^{7(n-2)/2}}{(i-1)^{2(i-1)} (i-1)! (j-i-1)^{2(j-i-1)} (j-i-1)! (n-j)^{2(n-j)} (n-j)!}.
\end{align}
Note that we have the combinatorial inequality $\frac{(n-2)!}{(i-1)!(j-i-1)!(n-j)!} \le 3^{n-2}$.
Now we substitute \eqref{ineq-D2u-||h||} to \eqref{eq-norm-D2u} to establish
\begin{align*}
    & \left\| D^2_{(r,w),(s,z)} u(t,x) \right\|_2^2 \\
    \le& G_{t-s}^2(x-z) G_{s-r}^2(z-w) \sum_{n \ge 2} n(n-1) \\
    & \times \sum_{1\le i<j \le n} \dfrac{C^{n-2} (n-2)! t^{7(n-2)/2}}{(i-1)^{2(i-1)} (i-1)! (j-i-1)^{2(j-i-1)} (j-i-1)! (n-j)^{2(n-j)} (n-j)!} \\
    \le& G_{t-s}^2(x-z) G_{s-r}^2(z-w) \sum_{n \ge 2} n(n-1) \sum_{1\le i<j \le n} \dfrac{C^{n-2} t^{7(n-2)/2}} {(i-1)^{2(i-1)} (j-i-1)^{2(j-i-1)} (n-j)^{2(n-j)}}.
\end{align*}
Using Lemma \ref{le:sum-frac-ineq} and Stirling's formula,
\begin{align*}
    &\sum_{n \ge 2} n(n-1) \sum_{1\le i<j \le n} \dfrac{C^{n-2} t^{7(n-2)/2}}{(i-1)^{2(i-1)} (j-i-1)^{2(j-i-1)} (n-j)^{2(n-j)}} \\
    &\le \sum_{n \ge 2}\frac{1}{2} n^2 (n-1)^2 \frac{C^{n-2} t^{7(n-2)/2}}{(n-2)^{2(n-2)}}
    \le 2\sum_{n \ge 0}  \frac{C^{n} t^{7n/2}}{(n!)^2} \le C\exp\left(c\, t^{7/4}\right).
\end{align*}
Hence,
\begin{equation*}
     \left\| D^2_{(r,w),(s,z)} u(t,x) \right\|_2 \le C\exp\left(c\, t^{7/4}\right) G_{t-s}(x-z) G_{s-r}(z-w).
\end{equation*}

For general $p\ge2$, by hypercontractivity \eqref{e:hyperc},
we obtain
\[
\|D^2_{(r,w),(s,z)} u(t,x)\|_p
\le C\exp\left(c\,  p^{1/2}t^{7/4}\right) G_{t-s}(x-z) G_{s-r}(z-w),
\]
which is the desired inequality. This completes the proof.
\end{proof}

\section{Proof of Theorem \ref{th:main}}\label{se:main-proof}

\subsection{Spatial ergodicity}

In this subsection, we  prove the strict stationarity and spatial ergodicity of $u(t,x)$ in Theorem \ref{th:main} (1).

\begin{proof}[Proof of Theorem \ref{th:main} (1)]
For the strict stationarity, it suffices to show that, for any $m\in\N$ and any $x_1, \dots, x_m, h\in \R$,
\begin{equation}\label{e:station}
    \big(u(t,x_1),\dots, u(t,x_m) \big) \overset{d}{=} \big(u(t,x_1+h),\dots, u(t,x_m+h) \big).
\end{equation}
Applying \eqref{e:chaos-ex} and \eqref{eq-def-f_n} to obtain the following chaos expansion
\begin{align*}
    u(t,x_i+h)= 1 + \sum_{n\ge 1} \int_{\Delta_n(t)\times\R^n} &G_{t-t_n}(x_i+h-y_n) \prod_{j=1}^{n-1} G_{t_{j+1}-t_j}(y_{j+1}-y_j)\\
    &\qquad \times W(\ud t_1,\ud y_1)\cdots W(\ud t_n,\ud y_n),
\end{align*}
with $\Delta_n(t)$ given in \eqref{e:de-delta-nt}. For $\varphi\in\cH$, define $W^h(\varphi):= W(\varphi_h)$ and $\varphi_h(r,z)= \varphi(r,z-h)$. Then, by the change of variable, 
\begin{align*}
    u(t,x_i+h)= 1+ \sum_{n\ge 1} \int_{\Delta_n(t)\times\R^n} &G_{t-t_n}(x_i-y_n) \prod_{j=1}^{n-1} G_{t_{j+1}-t_j}(y_{j+1}-y_j)\\
    &\qquad \times W^h(\ud t_1,\ud y_1)\cdots W^h(\ud t_n,\ud y_n)
\end{align*}
Since the covariance depends on the difference of the spatial variables, we have $W^h\overset{d}{=} W$ and hence \eqref{e:station} holds.

To prove the spatial ergodicity, by \cite[Lemma~4.2]{Balan2024HyperbolicTAMS}, it suffices to show that
\begin{align*}
    \lim_{R \to +\infty} \frac{\operatorname{Var}\bigl(U_R(t)\bigr)}{R^2} = 0,
\end{align*}
where
\begin{align} \label{eq-def-U}
    U_R(t) = \int_{-R}^R g \bigg( \sum_{j=1}^k b_j \, u(t,x+\zeta_j) \bigg) \ud x,
\end{align}
with arbitrary \(k \in \mathbb{N}\), \(b_1,\ldots,b_k,\zeta_1,\ldots,\zeta_k \in \mathbb{R}\), and \(g(\cdot) \in \{\sin(\cdot),\cos(\cdot)\}\). We only treat the case \(g(x) = \sin(x)\); the other case is almost identical.

By the Gaussian--Poincar\'e inequality \eqref{e:Poincare},
\begin{align} \label{ineq-Var(U_R)}
    \operatorname{Var}(U_R)
    &\le \mathbb{E}\!\left[ \| DU_R(t) \|_{\mathcal{H}}^2 \right] \notag\\
    &= \int_{\mathbb{R}_+^2} \int_{\mathbb{R}^2} \mathbb{E}\!\left[ D_{(s,z)} U_R(t) \, D_{(s',z')} U_R(t) \right] p_{|s-s'|}(z-z') \ud z\ud z'\ud s\ud s'.
\end{align}
Using \eqref{eq-def-U} and \eqref{eq-prelim-D}, we obtain
\begin{align} \label{ineq-DU_R}
    \bigl| D_{(s,z)} U_R(t) \bigr|
    &= \bigg| \int_{-R}^R \cos \bigg( \sum_{j=1}^k b_j u(t,x+\zeta_j) \bigg) \sum_{j=1}^k b_j \, D_{(s,z)} u(t,x+\zeta_j) \ud x \bigg| \notag\\
    &\le \int_{-R}^R \sum_{j=1}^k |b_j| \, \bigl| D_{(s,z)} u(t,x+\zeta_j) \bigr| \ud x.
\end{align}
Plugging \eqref{ineq-DU_R} into \eqref{ineq-Var(U_R)}, we get
\begin{align} \label{ineq-U_R-1}
     \operatorname{Var}(U_R)
    &\le \int_{\mathbb{R}_+^2} \int_{\mathbb{R}^2} \int_{[-R,R]^2} \sum_{j_1,j_2=1}^k |b_{j_1}| |b_{j_2}| \notag\\
    &\qquad \times \mathbb{E}\!\left[ \bigl| D_{(s,z)} u(t,x_1+\zeta_{j_1}) \bigr| \, \bigl| D_{(s',z')} u(t,x_2+\zeta_{j_2}) \bigr| \right] \notag\\
    &\qquad \times p_{|s-s'|}(z-z') \ud x_1\ud x_2\ud z\ud z'\ud s\ud s'.
\end{align}
By the Cauchy--Schwarz inequality and Theorem~\ref{Thm-Du},
\begin{align} \label{ineq-U_R-2}
     \mathbb{E}\!\left[ \bigl| D_{(s,z)} u(t,x_1+\zeta_{j_1}) \bigr| \, \bigl| D_{(s',z')} u(t,x_2+\zeta_{j_2}) \bigr| \right]
     &\le \bigl\| D_{(s,z)} u(t,x_1+\zeta_{j_1}) \bigr\|_2 \, \bigl\| D_{(s',z')} u(t,x_2+\zeta_{j_2}) \bigr\|_2 \notag \\
     &\le C^2 \, G_{t-s}(x_1+\zeta_{j_1}-z) \, G_{t-s'}(x_2+\zeta_{j_2}-z').
\end{align}
Substituting \eqref{ineq-U_R-2} into \eqref{ineq-U_R-1}, we obtain
\begin{align} \label{ineq-U_R-3}
    \operatorname{Var}(U_R)
    &\le C^2 \sum_{j_1,j_2=1}^k |b_{j_1}| |b_{j_2}| \int_0^t \int_0^t \int_{[-R,R]^2} \int_{\mathbb{R}^2} G_{t-s}(x_1+\zeta_{j_1}-z) \notag \\
    &\qquad \times G_{t-s'}(x_2+\zeta_{j_2}-z') \, p_{|s-s'|}(z-z') \ud z\ud z'\ud x_1\ud x_2\ud s\ud s'.
\end{align}
Now make the change of variables $u = z - (x_1+\zeta_{j_1})$ and $v = z' - (x_2+\zeta_{j_2})$.
Then \eqref{ineq-U_R-3} becomes
\begin{align} \label{ineq-U_R-4}
    \operatorname{Var}(U_R)
    &\le C^2 \sum_{j_1,j_2=1}^k |b_{j_1}| |b_{j_2}| \int_0^t \int_0^t \int_{\mathbb{R}^2} G_{t-s}(u) G_{t-s'}(v) \notag \\
    &\qquad \times \left( \int_{[-R,R]^2} p_{|s-s'|}(x_1 - x_2 + \zeta_{j_1} - \zeta_{j_2} + u - v) \ud x_1\ud x_2 \right) \ud u\ud v\ud s\ud s'.
\end{align}
And then we have
\begin{align*}
    &\int_{[-R,R]^2} p_{|s-s'|}(x_1 - x_2 + \zeta_{j_1} - \zeta_{j_2} + u - v) \ud x_1\ud x_2\\
    &\le \int_{[-R,R]} \bigg( \int_{\R} p_{|s-s'|}(x_1 - x_2 + \zeta_{j_1} - \zeta_{j_2} + u - v) \ud x_1 \bigg)\ud x_2\\
    & \le \int_{[-R,R]} 1 \ud x_2 = 2R.
\end{align*}
Substituting this into \eqref{ineq-U_R-4}, we get
\[
\operatorname{Var}(U_R)
\le 2R \, C^2 \sum_{j_1,j_2=1}^k |b_{j_1}| |b_{j_2}| \int_0^t \int_0^t \left( \int_{\mathbb{R}} G_{t-s}(u) \ud u \right) \left( \int_{\mathbb{R}} G_{t-s'}(v) \ud v \right) \ud s\ud s'.
\]
Since \(\int_{\mathbb{R}} G_{t-s}(u) \ud u = t-s \le t\) and \(\int_{\mathbb{R}} G_{t-s'}(v) \ud v = t-s' \le t\), we obtain
\[
\operatorname{Var}(U_R) \le 2R \, C^2 \, t^4 \sum_{j_1,j_2=1}^k |b_{j_1}| |b_{j_2}| \le C' R,
\]
where \(C'\) depends only on \(t, k, b_1,\ldots,b_k\). Therefore,
\[
\lim_{R\to\infty} \frac{\operatorname{Var}(U_R)}{R^2} \le \lim_{R\to\infty} \frac{C' R}{R^2} = 0.
\]
This completes the proof.
\end{proof}

\subsection{Asymptotic covariance}

In this subsection, we present the proof of asymptotic covariance in Theorem \ref{th:main} (2).

\begin{lemma}\label{le:estimate-2.5}
    For any measurable function $g:(\R_+\times \R)^n\to \R_+$, we have
    \begin{align*}
        &\sum_{\sigma\in\mathcal{S}_n} \int_{\Delta_n(t)} \ud \mathbf{t} \int_{[0,s]^n} \ud \mathbf{s} \int_{\R^n} \ud\boldsymbol{\xi}\: \one_{\left\{0<s_{\sigma(1)}<\cdots<s_{\sigma(n)}<s\right\}}\\
        &\qquad \times  g(t_1,\xi_1,\dots,t_n,\xi_n) g\left(s_{\sigma(1)},\xi_{\sigma(1)},\dots,s_{\sigma(n)},\xi_{\sigma(n)}\right) \prod_{j=1}^n \cF p_{|t_j-s_j|}(\xi_j)\\
        &\le  t^n \int_{\Delta_n(t)} \ud \mathbf{t} \int_{\R^n} \ud\boldsymbol{\xi} \: g(t_1,\xi_1,\dots,t_n,\xi_n)^2 ,
    \end{align*}
    with $0<s\le t$ and $\Delta_n(t)$ is given in \eqref{e:de-delta-nt}.
\end{lemma}
\begin{proof}
    Applying $|ab|\le \frac{a^2+b^2}{2}$, we have that the left hand side is bounded by
    \begin{align*}
        &\frac{1}{2} \sum_{\sigma\in\mathcal{S}_n} \int_{\Delta_n(t)} \ud \mathbf{t} \int_{[0,s]^n} \ud \mathbf{s} \int_{\R^n} \ud\boldsymbol{\xi}\:\one_{\left\{0<s_{\sigma(1)}<\cdots<s_{\sigma(n)}<s\right\}}   g(t_1,\xi_1,\dots,t_n,\xi_n)^2 \prod_{j=1}^n \cF p_{|t_j-s_j|}(\xi_j)\\
        &+\frac{1}{2} \sum_{\sigma\in\mathcal{S}_n} \int_{\Delta_n(t)} \ud \mathbf{t} \int_{[0,s]^n} \ud \mathbf{s} \int_{\R^n} \ud\boldsymbol{\xi}\: \one_{\left\{0<s_{\sigma(1)}<\cdots<s_{\sigma(n)}<s\right\}} \\
        &\qquad \qquad\qquad\qquad \times g\left(s_{\sigma(1)},\xi_{\sigma(1)},\dots,s_{\sigma(n)},\xi_{\sigma(n)}\right)^2 \prod_{j=1}^n \cF p_{|t_j-s_j|}(\xi_j)=:I_1+I_2.
    \end{align*}
    For the first part, by
    \begin{align*}
        \sum_{\sigma\in\mathcal{S}_n} \one_{\left\{0<s_{\sigma(1)}<\cdots<s_{\sigma(n)}<s\right\}} = 1,
    \end{align*}
    we have
    \begin{align*}
        I_1 &= \frac{1}{2}  \int_{\Delta_n(t)} \ud \mathbf{t} \int_{[0,s]^n} \ud \mathbf{s} \int_{\R^n} \ud\boldsymbol{\xi}\: g(t_1,\xi_1,\dots,t_n,\xi_n)^2 \prod_{j=1}^n \cF p_{|t_j-s_j|}(\xi_j)\\
        &\le \frac{1}{2}  \int_{\Delta_n(t)} \ud \mathbf{t}  \int_{\R^n} \ud\boldsymbol{\xi}\: g(t_1,\xi_1,\dots,t_n,\xi_n)^2   \bigg(\int_{[0,t]^n}\prod_{j=1}^n \cF p_{|t_j-s_j|}(\xi_j)  \ud \mathbf{s}\bigg).
    \end{align*}
    Since \(\cF p_{|t_j-s_j|}(\xi_j)=e^{-|t_j-s_j||\xi_j|^2/2}\le 1\) and the domain \([0,s]^n\subseteq[0,t]^n\) has volume at most \(t^n\), it follows that
    \begin{align*}
        I_1
        &\le \frac{1}{2} t^n  \int_{\Delta_n(t)} \ud \mathbf{t}  \int_{\R^n} \ud\boldsymbol{\xi}\: g(t_1,\xi_1,\dots,t_n,\xi_n)^2 .
    \end{align*}

 For the second part, since
\[
\prod_{j=1}^n \cF p_{|t_j-s_j|}(\xi_j) \le 1,
\]
we can simultaneously relabel the pairs
\((s_{\sigma(j)},\xi_{\sigma(j)})\) as \((s_j,\xi_j)\) in each
term of the sum. Thus,
\begin{align*}
    I_2
    &\le \frac{n!}{2}
    \int_{\Delta_n(t)} \ud \mathbf{t}
    \int_{\Delta_n(s)} \ud \mathbf{s}
    \int_{\R^n} \ud\boldsymbol{\xi}\:
    g(s_1,\xi_1,\dots,s_n,\xi_n)^2\\
    &= \frac{n!}{2} |\Delta_n(t)|
    \int_{\Delta_n(s)} \ud \mathbf{s}
    \int_{\R^n} \ud\boldsymbol{\xi}\:
    g(s_1,\xi_1,\dots,s_n,\xi_n)^2\\
    &= \frac{1}{2} t^n
    \int_{\Delta_n(s)} \ud \mathbf{s}
    \int_{\R^n} \ud\boldsymbol{\xi}\:
    g(s_1,\xi_1,\dots,s_n,\xi_n)^2,
\end{align*}
where we used \(n!|\Delta_n(t)|=t^n\).

Finally, since \(s\le t\), we have
\(\Delta_n(s)\subseteq \Delta_n(t)\), and therefore
\begin{align*}
    I_1+I_2
    &\le \frac{t^n}{2}
    \int_{\Delta_n(t)} \ud \mathbf{t}
    \int_{\R^n} \ud\boldsymbol{\xi}\:
    g(t_1,\xi_1,\dots,t_n,\xi_n)^2\\
    &\quad + \frac{t^n}{2}
    \int_{\Delta_n(s)} \ud \mathbf{s}
    \int_{\R^n} \ud\boldsymbol{\xi}\:
    g(s_1,\xi_1,\dots,s_n,\xi_n)^2\\
    &\le t^n
    \int_{\Delta_n(t)} \ud \mathbf{t}
    \int_{\R^n} \ud\boldsymbol{\xi}\:
    g(t_1,\xi_1,\dots,t_n,\xi_n)^2.
\end{align*}
This completes the proof.

\end{proof}

Next, we prove the asymptotic covariance in Theorem \ref{th:main} (2).

\begin{proof}[Proof of Theorem \ref{th:main} (2)]
    By \eqref{e:de-rho}, \eqref{e:infn-imgm} and \eqref{eq-series-u}, we have for $0<s\le t<\infty$ and $x,y\in\R$, 
    \begin{align}\label{e:d-o-x-y}
        &\rho_{t,s}(x-y)=\bE[u(t,x)u(s,y)]-1 
        = \sum_{n\ge1} n! \langle \widetilde{f}_n(\cdot;t,x), \widetilde{f}_n(\cdot;s,y) \rangle_{\cH^{\otimes n}} \notag\\
        &=\sum_{n\ge1} n! \langle f_n(\cdot;t,x), \widetilde{f}_n(\cdot;s,y) \rangle_{\cH^{\otimes n}} \notag\\
        &= \sum_{n\ge1} (2\pi)^{-n}\sum_{\sigma\in\mathcal{S}_n} \int_{\Delta_n(t)} \ud \mathbf{t} \int_{[0,s]^n} \ud \mathbf{s} \int_{\R^n}\ud\boldsymbol{\xi} 
        e^{-i (x-y) \cdot \sum_{j=1}^n \xi_j} \notag\\
     &\quad \times \cF f_n (\mathbf{t},\cdot;t,0) (\boldsymbol\xi) \overline{\cF f_n^\sigma (\mathbf{s},\cdot;s,0) (\boldsymbol\xi)} \prod_{j=1}^n \cF p_{|t_j-s_j|}(\xi_j) =:\sum_{n\ge1}\frac{1}{n!} \Phi_n(t,s;x-y).
    \end{align}
  Then, by the change of variable, we have
     \begin{align*}
        & \frac{\bE[F_R(t)F_R(s)]}{R} = \int_{[-R,R]^2} \frac{\bE[u(t,x)u(s,y)]-1 }{R}\ud x\ud y\\
        & =\sum_{n\ge1}\int_{[-R,R]^2} \frac{\Phi_n(t,s;x-y) }{n! R}\ud x\ud y
        = \sum_{n\ge1}\int_{-2R}^{2R} \frac{2R-|x|}{R} \frac{\Phi_n(t,s;x)}{n!}\ud x.
     \end{align*}
     By dominated convergence theorem, to prove 
     \begin{align*}
         \lim_{R\to\infty} \frac{\bE[F_R(t)F_R(s)]}{R} =2\int_{\R}\rho_{t,s}(z)\ud z= 2 \sum_{n\ge1}\int_{\R}  \frac{\Phi_n(t,s;z)}{n!}\ud z,
     \end{align*}
     it is sufficient to show that
     \begin{equation}\label{e:Phi1}
        \sum_{n\ge1}\frac{1}{n!} \int_{\R} \Phi_n(t,s;z) \ud z<\infty.
     \end{equation}
     We remark that, by the monotone convergence theorem and the fact that $\Phi_n(t,s;z)\ge0$ for all $z\in\R$, the claim \eqref{e:Phi1} is equivalent to
     \begin{equation}\label{e:Phi}
         \sup_{\e>0} \sum_{n\ge1}\frac{1}{n!} \int_{\R} \Phi_n(t,s;z) e^{-\frac{\e}{2}|z|^2} \ud z<\infty.
     \end{equation}
     Next, we prove \eqref{e:Phi}.

     For $n=1$, integrating $\ud z$, $\ud x_1$, $\ud y_1$ one by one, we have
     \begin{align*}
         &\int_\R \Phi_1(t,s;z) \ud z\\
         &=\int_0^t\ud t_1 \int_0^s\ud s_1 \int_{\R^3}\ud x_1\ud y_1\ud z \times G_{t-t_1}(z-x_1) G_{s-s_1}(y_1) p_{|t_1-s_1|}(x_1-y_1)\\
         &= \int_0^t\ud t_1\int_0^s\ud s_1  (t-t_1)(s-s_1) = \frac{t^2 s^2}{4}.
     \end{align*}

     It is clear that $\Phi_n(t,s;z)\le \Phi_n(t,t;z)$ for $s\le t$. For $n\ge2$, computing the integral with respect to $\ud z$, we have
     \begin{align*}
         I_{n,\e}&:=\frac{1}{2\pi} \int_{\R} \Phi_n(t,s;z) e^{-\frac{\e}{2}|z|^2} \ud z 
         \le  \frac{1}{2\pi} \int_{\R} \Phi_n(t,t;z) e^{-\frac{\e}{2}|z|^2} \ud z\\
         &= (2\pi)^{-n} n!\sum_{\sigma\in\mathcal{S}_n} \int_{\Delta_n(t)} \ud \mathbf{t} \int_{[0,t]^n} \ud \mathbf{s} \int_{\R^n}\ud\boldsymbol{\xi} 
         \times p_{\e}\bigg(\sum_{j=1}^n \xi_j \bigg) \\
     &\qquad  \times \cF f_n (\mathbf{t},\cdot;t,0) (\boldsymbol\xi) \overline{\cF f_n^\sigma (\mathbf{s},\cdot;t,0) (\boldsymbol\xi)} \prod_{j=1}^n \cF p_{|t_j-s_j|}(\xi_j)\\
     &\le (2\pi)^{-n} n! t^n \int_{\Delta_n(t)} \ud \mathbf{t} \int_{\R^n} \ud\boldsymbol{\xi} \: p_{\e}\bigg(\sum_{j=1}^n \xi_j \bigg) \prod_{j=1}^n \left|\cF G_{t_{j+1}-t_j}(\xi_1+\dots+ \xi_j )\right|^2,
     \end{align*}
     where we have used Lemma \ref{le:estimate-2.5} in the last step. By the change of variable
     \begin{align*}
         \eta_j=\xi_1+\dots+ \xi_j,
     \end{align*}
     we have
     \begin{align*}
         I_{n,\e}&\le (2\pi)^{-n} n! t^n \int_{\Delta_n(t)} \ud \mathbf{t} \int_{\R^n} \ud\boldsymbol{\eta} \: p_{\e}( \eta_n) \prod_{j=1}^n \left|\cF G_{t_{j+1}-t_j}(\eta_j )\right|^2\\
         &= (2\pi)^{-n} n! t^n \int_{\Delta_n(t)} \ud \mathbf{t} \int_{\R^n} \ud\boldsymbol{\eta} \: p_{\e}( \eta_n) \prod_{j=1}^n \frac{\sin^2((t_{j+1}-t_j)|\eta_j|)}{|\eta_j|^2}\\
         &\le (2\pi)^{-n} n! t^{n+2} \int_{\Delta_n(t)} \bigg( \prod_{j=1}^{n-1} \int_{\R} \frac{\sin^2((t_{j+1}-t_j)|\eta_j|)}{|\eta_j|^2}\ud \eta_j \bigg)\ud \mathbf{t}.
     \end{align*}
     Using the standard integral
     \begin{equation*}
         \int_\R \frac{\sin^2(ax)}{x^2}\ud x=\pi a, \quad \text{for }a>0,
     \end{equation*}
      we have
      \begin{align*}
          I_{n,\e} & \le (2\pi)^{-n} n! t^{n+2} \pi^{n-1} \int_{\Delta_n(t)}  \prod_{j=1}^{n-1} (t_{j+1}-t_j) \ud \mathbf{t}\le C^n t^{3n+1} .
      \end{align*}
     Then,
     \begin{align*}
         &\sup_{\e>0} \sum_{n\ge1}\frac{1}{n!} \int_{\R} \Phi_n(t,s;z) e^{-\frac{\e}{2}|z|^2} \ud z
         \le  \frac{t^2 s^2}{4} + \sum_{n\ge2}\frac{C^n t^{3n+1} }{n!}<\infty.
     \end{align*}
     This completes the proof.
\end{proof}

\subsection{Quantitative central limit theorem}

In this subsection, we prove the quantitative central limit theorem in Theorem \ref{th:main} (3).

The following proposition is an analogue of \cite[Proposition 1.9]{Balan2022The} which will be used in the proofs of Propositions \ref{prop:1.8} and \ref{prop:conver-FDD}. We write $f\in |\cH^{\otimes n}|$ to mean that $f$ is a real valued function and $|f(\cdot)|\in \cH^{\otimes n}$.

\begin{proposition}\label{prop:1.9}
    If $F,G\in\D^{2,4}$  have mean zero such that with probability one, $DF,DG\in|\cH|$ and $D^2 F,D^2 G\in|\cH^{\otimes 2}|$, then
    \begin{equation}\label{e:prop1.9}
        \Var\left( \langle DF,-DL^{-1}G\rangle_{\cH}\right) = \bE\left[\left|\Cov(F,G)- \langle DF,-DL^{-1}G\rangle_{\cH} \right|^2 \right] \le 2A_1+ 2A_2,
    \end{equation}
    where
    \begin{align*}
        A_1 &:=  \int_{\R_+^6}\ud r\ud r'\ud s\ud s'\ud v\ud v' \int_{\R^6}\ud w\ud w'\ud z\ud z'\ud y\ud y' 
        p_{|r-r'|}(w-w') p_{|s-s'|}(z-z') p_{|v-v'|}(y-y')\\
        &\qquad \times \left\Vert D^2_{(r,w),(s,z)} F\right\Vert_4  \left\Vert D^2_{(v,y),(s',z')} F\right\Vert_4 \left\Vert D_{(r',w')}G\right\Vert_4  \left\Vert D_{(v',y')}G\right\Vert_4, 
    \end{align*}
    and $A_2$ is defined by switching the positions of $F,G$ in the definition of $A_1$.
\end{proposition}
\begin{proof}
    Using the duality formula \eqref{e:duality} and the identity $L=-\delta D$, we have
    \begin{align*}
        \E\left[\langle DF,-DL^{-1}G\rangle_{\cH}\right] = \E\left[F(-\delta D)L^{-1}G\right]
        = \E\left[FLL^{-1}G\right] = \E\left[FG\right] = \Cov(F,G),
    \end{align*}
    which implies the equality in \eqref{e:prop1.9}. By the Gaussian Poincar\'e inequality \eqref{e:Poincare} and Lemma \ref{le:DDFDG}, we have
    \begin{align*}
        &\Var\left(\langle DF,-DL^{-1}G\rangle_{\cH}\right)
        \le \E\left[\Vert D\langle DF,-DL^{-1}G\rangle_{\cH} \Vert_{\cH}^2\right]\\
        &\le 2\E\left[\Vert \langle D^2F,-DL^{-1}G\rangle_{\cH} \Vert_{\cH}^2\right]+ 2 \E\left[\Vert \langle DF,-D^2L^{-1}G\rangle_{\cH} \Vert_{\cH}^2\right].
    \end{align*}
    We will show that the first term is bounded by $A_1$ and the other one can be bounded by $A_2$. Applying \eqref{eq:DLF-Pt} and Minkowski inequality, we can see that
    \begin{equation*}
       \Vert \langle D^2F,-DL^{-1}G\rangle_{\cH} \Vert_{\cH}
        =  \left\Vert \int_0^\infty e^{-t} \langle D^2F,P_t DG\rangle_{\cH}  \ud t \right\Vert_{\cH} 
        \le  \int_0^\infty e^{-t} \left\Vert\langle D^2F,P_t DG\rangle_{\cH} \right\Vert_{\cH} \ud t.
    \end{equation*}
    Then, using \eqref{e:norm-cHn} and Cauchy-Schwarz inequality, we have
    \begin{align*}
        &\E\left[\Vert \langle D^2F,-DL^{-1}G\rangle_{\cH} \Vert_{\cH}^2\right]\\
        &\le \E \int_0^\infty \ud t e^{-t} \int_{\R_+^6}\ud r\ud r'\ud s\ud s'\ud v\ud v' \int_{\R^{6d}}\ud w\ud w'\ud z\ud z'\ud y\ud y' \\
        &\qquad \times 
        p_{|r-r'|}(w-w') p_{|s-s'|}(z-z') p_{|v-v'|}(y-y')\\
        &\qquad \times \left[D^2_{(r,w),(s,z)} F\right] \left[D^2_{(v,y),(s',z')} F\right] \left[P_t D_{(r',w')}G\right] \left[P_t D_{(v',y')}G\right].
    \end{align*}
    Applying H\"older inequality and the contraction property $\Vert P_t D_{(r',w')}G\Vert_4 \le \Vert D_{(r',w')}G\Vert_4$, we can obtain 
    \begin{equation*}
        \E\left[\Vert \langle D^2F,-DL^{-1}G\rangle_{\cH} \Vert_{\cH}^2\right] \le A_1.
    \end{equation*}
    Using the same approach, we can prove
    \begin{equation*}
        \E\left[\Vert \langle DF,-D^2L^{-1}G\rangle_{\cH} \Vert_{\cH}^2\right]\le A_2.
    \end{equation*}
    This completes the proof.
\end{proof}

The following proposition coincides with \cite[Proposition~4.4]{wang2026central}, while we include a proof here for the sake of completeness. 

\begin{proposition}\label{prop:1.8}
    If $F\in\bD^{2,4}$ has mean zero and variance $\sigma^2\in(0,\infty)$ such that with probability $1$, $DF\in|\cH|$ and $D^2F\in|\cH^{\otimes 2}|$, then
    \begin{equation*}
        d_{TV}(F,Z)\le \frac{4}{\sigma^2}\sqrt{\cA},
    \end{equation*}
    where $Z\sim N(0,\sigma^2)$ and 
    \begin{align*}
        \cA &:= \int_{\R_+^6}\ud r\ud r'\ud s\ud s'\ud v\ud v' \int_{\R^{6d}}\ud w\ud w'\ud z\ud z'\ud y\ud y' 
        p_{|r-r'|}(w-w') p_{|s-s'|}(z-z') p_{|v-v'|}(y-y')\\
        &\qquad \times \left\Vert D^2_{(r,w),(s,z)} F\right\Vert_4  \left\Vert D^2_{(v,y),(s',z')} F\right\Vert_4 \left\Vert D_{(r',w')}F\right\Vert_4  \left\Vert D_{(v',y')}F\right\Vert_4.
    \end{align*}
\end{proposition}
\begin{proof}
By the duality formula \eqref{e:duality} and the identity $L=-\delta D$, we have
\begin{equation*}
    \E\left[ \langle DF, -DL^{-1}F \rangle_{\cH} \right]
    =\E\left[  (-\delta DL^{-1}F)F  \right]
    =\E[F^2]= \sigma^2.
\end{equation*}
    Using the general Malliavin-Stein bound \cite[(5.1.4)]{Nourdin2012Normal} (see also \cite[(1.26)]{Balan2022The}), we obtain
    \begin{align*}
        d_{TV}(F,Z) &\le \frac{2}{\sigma^2} \E\left[ \left| \sigma^2- \langle DF, -DL^{-1}F\rangle_{\cH} \right| \right]\\
        &\le \frac{2}{\sigma^2} \sqrt{\Var\left( \langle DF,-DL^{-1}F\rangle_{\cH}\right)} 
        \le \frac{4}{\sigma^2}\sqrt{\cA},
    \end{align*}
    where we have used Cauchy-Schwarz inequality in the second inequality and Proposition \ref{prop:1.9} in the last inequality. The proof is complete.
\end{proof}

Next, we prove the quantitative central limit theorem.

\begin{proof}[Proof of Theorem \ref{th:main} (3)]
    By Proposition \ref{prop:1.8} applied to
    $F_R(t)/\sigma_R(t)$, we have
    \begin{equation} \label{ineq-dTV}
        d_{TV}\left(\frac{F_R(t)}{\sigma_R(t)},Z\right)
        \le \frac{4}{\sigma_R^2(t)}\sqrt{\mathcal{A}_R},
    \end{equation}
    where
    \begin{align} \label{eq-mathcal A}
        \mathcal{A}_R
        ={}& \int_{(0,t)^6}
        \ud r\ud s\ud v\ud s'\ud v'\ud r'
        \int_{\mathbb{R}^{6}}
        \ud w\ud w'\ud z\ud z'\ud y\ud y'
        \nonumber\\
        &\times p_{|r-r'|}(w-w')
        p_{|s-s'|}(z-z')p_{|v-v'|}(y-y')
        \nonumber\\
        & \times
        \left\Vert D^2_{(r,w),(s,z)}F_R(t)\right\Vert_4
        \left\Vert D^2_{(v,y),(s',z')}F_R(t)\right\Vert_4
        \left\Vert D_{(r',w')}F_R(t)\right\Vert_4
        \left\Vert D_{(v',y')}F_R(t)\right\Vert_4.
    \end{align}
    By Minkowski's inequality and Theorem \ref{Thm-Du}, we get
    \begin{align} \label{ineq-DF-1}
        \left\|D_{(r',w')}F_R(t)\right\|_4
        &= \left\|\int_{-R}^R
            D_{(r',w')}\bigl(u(t,x)-1\bigr)\ud x\right\|_4
        \nonumber\\
        &\le \int_{-R}^R
            \left\|D_{(r',w')}u(t,x)\right\|_4\ud x
        \le C_t\int_{-R}^R G_{t-r'}(x-w')\ud x,
    \end{align}
    where $C_t$ is a positive constant depending on $t$ that may
    vary from line to line. Similarly,
    \begin{align} \label{ineq-DF-2}
        \left\|D_{(v',y')}F_R(t)\right\|_4
        \le C_t\int_{-R}^R G_{t-v'}(x-y')\ud x.
    \end{align}

    For $a,b\in(0,t)$ and $\xi,\eta\in\mathbb{R}$, define
    \[
        H_t(a,\xi;b,\eta;x)=
        \begin{cases}
            G_{t-b}(x-\eta)G_{b-a}(\eta-\xi), & a<b,\\
            G_{t-a}(x-\xi)G_{a-b}(\xi-\eta), & b<a,\\
            0, & a=b.
        \end{cases}
    \]
    By Minkowski's inequality, Theorem \ref{Thm-D2u}, and the
    symmetry of the second Malliavin derivative, we have, for $r\ne s$,
    \begin{align} \label{ineq-D2F-1}
        \left\|D^2_{(r,w),(s,z)}F_R(t)\right\|_4
        &\le \int_{-R}^R
            \left\|D^2_{(r,w),(s,z)}u(t,x)\right\|_4\ud x
        \le C_t\int_{-R}^R H_t(r,w;s,z;x)\ud x.
    \end{align}
    Similarly, for $v\ne s'$,
    \begin{align} \label{ineq-D2F-2}
        \left\|D^2_{(v,y),(s',z')}F_R(t)\right\|_4
        \le C_t\int_{-R}^R H_t(v,y;s',z';x)\ud x.
    \end{align}

    Substituting \eqref{ineq-DF-1}, \eqref{ineq-DF-2},
    \eqref{ineq-D2F-1}, and \eqref{ineq-D2F-2} into
    \eqref{eq-mathcal A}, we obtain
    \begin{align} \label{ineq-mathcal A}
        \mathcal{A}_R
        \le{}& C_t\int_{(0,t)^6}
        \ud r\ud s\ud v\ud s'\ud v'\ud r'
        \int_{\mathbb{R}^{6}}
        \ud w\ud w'\ud z\ud z'\ud y\ud y'
        \nonumber\\
        &\quad \times \int_{[-R,R]^4}
        \ud x_1\ud x_2\ud x_3\ud x_4\,
        p_{|r-r'|}(w-w')p_{|s-s'|}(z-z')
        p_{|v-v'|}(y-y')
        \nonumber\\
        &\quad \times H_t(r,w;s,z;x_1)H_t(v,y;s',z';x_2)
        G_{t-r'}(x_3-w')G_{t-v'}(x_4-y').
    \end{align}
    The two factors $H_t$ account for all four time orderings
    of the pairs $(r,s)$ and $(v,s')$, with the heat-kernel pairings
    fixed. The time diagonals have Lebesgue measure zero.

    Since, for $h>0$,
    \[
        \int_{\mathbb{R}}G_h(x)\ud x\le h,
        \qquad
        \int_{\mathbb{R}}p_h(x)\ud x\le 1,
    \]
    Tonelli's theorem allows us to integrate first in the order
    $x_4,x_3,x_2,y',y,z',w'$. In either ordering of $v$ and $s'$,
    the $x_2$ integral bounds the terminal wave kernel by $t$.
    The $y$ integral then bounds the wave kernel joining $y$ and
    $z'$ by $t$. Finally, we integrate in the order $w,z$ if
    $r<s$, and in the order $z,w$ if $s<r$, leaving only the
    integral in $x_1$. Thus
    \begin{align} \label{ineq-mathcal A-1}
        \mathcal{A}_R
        &\le C_t\int_{(0,t)^6}
        \ud r\ud s\ud v\ud s'\ud v'\ud r'
        \int_{-R}^R\ud x_1
        \le C_t R.
    \end{align}
    By Theorem \ref{th:main} (2), we have
    $\sigma_R^2(t)\sim C_tR$.
    The proof is concluded by substituting \eqref{ineq-mathcal A-1}
    into \eqref{ineq-dTV}.
\end{proof}

\subsection{Functional central limit theorem}

In this section, we include the proof of the functional central limit theorem in Theorem \ref{th:main} (4).

\begin{proof}[Proof of Theorem \ref{th:main} (4)]
    By  \cite[Theorem 7.1]{Billingsley1999Convergence}, to establish the functional central limit theorem in Theorem \ref{th:main} (4), it suffices to show the tightness in Proposition \ref{prop:tight} and the convergence of finite dimensional distributions in Proposition \ref{prop:conver-FDD}.
\end{proof}

\begin{proposition}\label{prop:tight}
For any $p \ge 2$ and $0\le s<t\le T$,
\begin{align*}
    \bigl\| F_R(t) - F_R(s) \bigr\|_p \le C_{T,p} \, R^{1/2} \bigl( |t-s|^{1/2} + |t-s| \bigr),
\end{align*}
where $C_{T,p}$ is a positive constant depending only on $T$ and $p$.
\end{proposition}

\begin{proof}
By \eqref{eq-def-F_R(t)} and the Wiener chaos expansion \eqref{eq-series-u} of the solution $u(t,x)$, we have
\begin{align*}
    F_R(t) - F_R(s)
    &= \int_{-R}^R \bigl( u(t,x) - u(s,x) \bigr) \ud x \\
    &= \sum_{n \ge 1} I_n \!\left( \int_{-R}^R \bigl( f_n(\cdot;t,x) - f_n(\cdot;s,x) \bigr) \ud x \right).
\end{align*}

By the hypercontractivity property, the orthogonality of the Wiener chaos spaces and Minkowski's inequality,
\begin{align} \label{ineq-norm-different-F}
    \bigl\| F_R(t) - F_R(s) \bigr\|_p
    &\le \sum_{n \ge 1} (p-1)^{n/2} \left\| I_n \!\left( \int_{-R}^R \bigl( f_n(\cdot;t,x) - f_n(\cdot;s,x) \bigr) \ud x \right) \right\|_2 \notag\\
    &= \sum_{n \ge 1} (p-1)^{n/2} (n!)^{1/2} \left\| \int_{-R}^R \bigl( \widetilde{f}_n(\cdot;t,x) - \widetilde{f}_n(\cdot;s,x) \bigr) \ud x \right\|_{\mathcal{H}^{\otimes n}} \notag\\
    &\le \sum_{n \ge 1} (p-1)^{n/2} (n!)^{-1/2} \sum_{\sigma \in \mathcal{S}_n} \left\| \int_{-R}^R \bigl( f_n^\sigma(\cdot;t,x) - f_n^\sigma(\cdot;s,x) \bigr) \ud x \right\|_{\mathcal{H}^{\otimes n}},
\end{align}
where $f_n^\sigma$ denotes the permutation of the kernel $f_n$ associated with $\sigma \in \mathcal{S}_n$.

For $\sigma \in \mathcal{S}_n$, the Fourier transform of $f_n^\sigma(\mathbf{t},\cdot\,;t,x)$ with respect to the spatial variable satisfies
\begin{align} \label{eq-Fourier-decomp}
\begin{aligned}
    &\int_{-R}^R \bigl( \mathcal{F} f_n^\sigma(\mathbf{t},\cdot;t,x)(\boldsymbol{\xi}) - \mathcal{F} f_n^\sigma(\mathbf{t},\cdot;s,x)(\boldsymbol{\xi}) \bigr) \ud x \\
    &\quad = \int_{-R}^R e^{-i x \sum_{j=1}^n \xi_j} \ud x \, \Bigl( F_1^\sigma(\mathbf{t},\boldsymbol{\xi}) + F_2^\sigma(\mathbf{t},\boldsymbol{\xi}) \Bigr),
\end{aligned}
\end{align}
where the two terms correspond to the two sources of the difference:
\begin{align*}
    F_1^\sigma(\mathbf{t},\boldsymbol{\xi})
    &:= \left( \one_{\{0<t_{\sigma(1)}<\cdots<t_{\sigma(n)}<t\}} - \one_{\{0<t_{\sigma(1)}<\cdots<t_{\sigma(n)}<s\}} \right) \\
    &\qquad \times \prod_{j=1}^n \mathcal{F} G_{t_{\sigma(j+1)}-t_{\sigma(j)}} \bigl( \xi_{\sigma(1)} + \cdots + \xi_{\sigma(j)} \bigr), \\
    F_2^\sigma(\mathbf{t},\boldsymbol{\xi})
    &:= \one_{\{0<t_{\sigma(1)}<\cdots<t_{\sigma(n)}<s\}} 
   \times \Bigl( \mathcal{F} G_{t-t_{\sigma(n)}} - \mathcal{F} G_{s-t_{\sigma(n)}} \Bigr) \bigl( \xi_{\sigma(1)} + \cdots + \xi_{\sigma(n)} \bigr) \\
    &\qquad \times \prod_{j=1}^{n-1} \mathcal{F} G_{t_{\sigma(j+1)}-t_{\sigma(j)}} \bigl( \xi_{\sigma(1)} + \cdots + \xi_{\sigma(j)} \bigr).
\end{align*}
With the help of \eqref{eq-Fourier-decomp}, we obtain
\begin{align} \label{ineq-norm-different-5}
    &\left\| \int_{-R}^R \bigl( f_n^\sigma(\cdot;t,x) - f_n^\sigma(\cdot;s,x) \bigr) \ud x \right\|_{\mathcal{H}^{\otimes n}}^2 \notag\\
    &= (2\pi)^{-n}\int_{\mathbb{R}_+^{2n}} \int_{\mathbb{R}^n} \prod_{j=1}^n \mathcal{F} p_{|t_j-s_j|}(\xi_j) \ud \boldsymbol{\xi} \ud \mathbf{t} \ud \mathbf{s} 
     \times \left( \int_{-R}^R \bigl( \mathcal{F} f_n^\sigma(\mathbf{t},\cdot;t,x)(\boldsymbol{\xi}) - \mathcal{F} f_n^\sigma(\mathbf{t},\cdot;s,x)(\boldsymbol{\xi}) \bigr) \ud x \right) \notag\\
    &\qquad \times \overline{\bigg( \int_{-R}^R \bigl( \mathcal{F} f_n^\sigma(\mathbf{s},\cdot;t,y)(\boldsymbol{\xi}) - \mathcal{F} f_n^\sigma(\mathbf{s},\cdot;s,y)(\boldsymbol{\xi}) \bigr) \ud y \bigg)} \notag\\
    &= (2\pi)^{-n}\int_{[-R,R]^2} e^{-i(x-y) \sum_{j=1}^n \xi_j} \ud x \ud y \int_{\mathbb{R}_+^{2n}} \int_{\mathbb{R}^n} \prod_{j=1}^n \mathcal{F} p_{|t_j-s_j|}(\xi_j) \ud \boldsymbol{\xi} \ud \mathbf{t} \ud \mathbf{s} \notag\\
    &\qquad \times \Bigl( F_1^\sigma(\mathbf{t},\boldsymbol{\xi}) + F_2^\sigma(\mathbf{t},\boldsymbol{\xi}) \Bigr) \Bigl( \overline{F_1^\sigma(\mathbf{s},\boldsymbol{\xi})} + \overline{F_2^\sigma(\mathbf{s},\boldsymbol{\xi})} \Bigr) \notag\\
    &\le 2 (2\pi)^{-n} \int_{[-R,R]^2} e^{-i(x-y) \sum_{j=1}^n \xi_j} \ud x \ud y \int_{0<t_{\sigma(1)}<\cdots<t_{\sigma(n)}<t} \int_{0<s_{\sigma(1)}<\cdots<s_{\sigma(n)}<t} \int_{\mathbb{R}^n}  \ud \boldsymbol{\xi} \ud \mathbf{t} \ud \mathbf{s} \notag\\
    &\qquad  \times \prod_{j=1}^n \mathcal{F} p_{|t_j-s_j|}(\xi_j) \Bigl( |F_1^\sigma(\mathbf{t},\boldsymbol{\xi})|^2 + |F_2^\sigma(\mathbf{t},\boldsymbol{\xi})|^2 \Bigr) =: 2 (2\pi)^{-n} (I_1' + I_2').
\end{align}

By the change of variables $t_{\sigma(j)} = t_j'$, $s_{\sigma(j)} = s_j'$, $\xi_{\sigma(j)} = \xi_j'$, we have
\begin{align} \label{ineq-norm-different-6}
    I_1' &= \int_{[-R,R]^2} e^{-i(x-y) \sum_{j=1}^n \xi_j} \ud x \ud y \int_{\Delta_n(t)^2}\ud \mathbf{t} \ud \mathbf{s}  \int_{\mathbb{R}^n} \prod_{j=1}^n \mathcal{F} p_{|t_j-s_j|}(\xi_j) \ud \boldsymbol{\xi}  \notag\\
    &\qquad \times \bigl| \one_{\{0<t_1<\cdots<t_n<t\}} - \one_{\{0<t_1<\cdots<t_n<s\}} \bigr| \prod_{j=1}^n \bigl| \mathcal{F} G_{t_{j+1}-t_j}(\xi_1+\cdots+\xi_j) \bigr|^2,
\end{align}
with the convention $t_{n+1}=t$ and $\Delta_n(t)$ in \eqref{e:de-delta-nt}. Note that
\begin{align*}
    \int_{[-R,R]^2} e^{-i(x-y) \sum_{j=1}^n \xi_j} \ud x \ud y
    = \bigl| \mathcal{F} \one_{[-R,R]} \bigl( \textstyle\sum_{j=1}^n \xi_j \bigr) \bigr|^2 \ge 0.
\end{align*}
Using the estimate $|\sin(r|\xi|)| \le r|\xi|$ (so that $|\mathcal{F} G_r(\xi)| \le r$), we obtain
\begin{align} \label{ineq-norm-different-7}
\begin{aligned}
    I_1' &\le \int_{\Delta_n(t)^2}\ud \mathbf{t} \ud \mathbf{s} \int_{\mathbb{R}^n} \bigl| \mathcal{F} \one_{[-R,R]} \bigl( \textstyle\sum_{j=1}^n \xi_j \bigr) \bigr|^2 \prod_{j=1}^n \mathcal{F} p_{|t_j-s_j|}(\xi_j) \ud \boldsymbol{\xi}  \\
    &\qquad \times \bigl| \one_{\{0<t_1<\cdots<t_n<t\}} - \one_{\{0<t_1<\cdots<t_n<s\}} \bigr| \prod_{j=1}^n |t_{j+1}-t_j|^2 \\
    &\le \int_{\Delta_n(t)^2}\ud \mathbf{t} \ud \mathbf{s} \int_{\mathbb{R}^n} \bigl| \mathcal{F} \one_{[-R,R]}(\xi_n) \bigr|^2 \prod_{j=1}^n \mathcal{F} p_{|t_j-s_j|}(\xi_j) \ud \boldsymbol{\xi} \\
    &\qquad \times \bigl| \one_{\{0<t_1<\cdots<t_n<t\}} - \one_{\{0<t_1<\cdots<t_n<s\}} \bigr| \prod_{j=1}^n |t_{j+1}-t_j|^2,
\end{aligned}
\end{align}
where in the second inequality we used Lemma \ref{Lem-max}.

Noting that $\mathcal{F} \one_{[-R,R]}(\xi) = 2\sin(R\xi)/\xi$ is real-valued, we get
\begin{align} \label{ineq-norm-different-8}
\begin{aligned}
   & \int_{\mathbb{R}} \bigl| \mathcal{F} \one_{[-R,R]}(\xi_n) \bigr|^2 \mathcal{F} p_{|t_n-s_n|}(\xi_n) \ud \xi_n
    = 2\pi \int_{\mathbb{R}^2} \one_{[-R,R]}(x) \one_{[-R,R]}(y) p_{|t_n-s_n|}(x-y) \ud x \ud y \\
    &\qquad \le 2\pi \int_{\mathbb{R}^2} \one_{[-R,R]}(x) p_{|t_n-s_n|}(x-y) \ud x \ud y 
    = 2\pi \int_{\mathbb{R}} \one_{[-R,R]}(x) \ud x = 4\pi R,
\end{aligned}
\end{align}
where we used that $\int_{\mathbb{R}} p_{|t_n-s_n|}(x-y) \ud y = 1$.

Substituting \eqref{ineq-norm-different-8} into \eqref{ineq-norm-different-7}, we obtain
\begin{align*}
    I_1' &\le 4\pi R \int_{\Delta_n(t)^2}\ud \mathbf{t} \ud \mathbf{s} \int_{\mathbb{R}^{n-1}} \prod_{j=1}^{n-1} \mathcal{F} p_{|t_j-s_j|}(\xi_j) \ud \xi_1 \cdots \ud \xi_{n-1} \\
    &\qquad \times \bigl| \one_{\{0<t_1<\cdots<t_n<t\}} - \one_{\{0<t_1<\cdots<t_n<s\}} \bigr| \prod_{j=1}^n |t_{j+1}-t_j|^2 \\
    &\le R C^{n} \int_{\Delta_n(t)^2}\ud \mathbf{t} \ud \mathbf{s} \prod_{j=1}^{n-1} |t_j-s_j|^{-1/2}  \times \bigl| \one_{\{0<t_1<\cdots<t_n<t\}} - \one_{\{0<t_1<\cdots<t_n<s\}} \bigr| \prod_{j=1}^n |t_{j+1}-t_j|^2 \\
    &\le R C^{n} t^{(n+1)/2} \int_{\Delta_n(t)}\ud \mathbf{t} \bigl| \one_{\{0<t_1<\cdots<t_n<t\}} - \one_{\{0<t_1<\cdots<t_n<s\}} \bigr| \prod_{j=1}^n |t_{j+1}-t_j|^2,
\end{align*}
where we integrated $\ud \xi_1 \cdots \ud \xi_{n-1}$ in the second equality using the scaling property $\mathcal{F} p_t(\xi) = \mathcal{F} p_1(\sqrt{t}\xi)$, and integrated $\ud \mathbf{s}$ in the last inequality.

By the AM--GM inequality, $\prod_{j=1}^n |t_{j+1}-t_j|^2 \le n^{-2n} t^{2n}$ (since $\sum_{j=1}^n (t_{j+1}-t_j) = t - t_1 \le t$), and the region $\{ s < t_n < t \}$ has volume at most $t^{n-1}(t-s)/(n-1)!$. Hence
\begin{align} \label{ineq-norm-different-9}
    I_1' \le R C^n n^{-2n} (n!)^{-1} t^{(7n-1)/2} (t-s).
\end{align}

Next, we treat $I_2'$. By definition,
\begin{align} \label{ineq-norm-different-10}
    &I_2' = \int_{[-R,R]^2} e^{-i(x-y) \sum_{j=1}^n \xi_j} \ud x \ud y \int_{\Delta_n(t)^2}\ud \mathbf{t} \ud \mathbf{s} \int_{\mathbb{R}^n} \prod_{j=1}^n \mathcal{F} p_{|t_j-s_j|}(\xi_j) \ud \boldsymbol{\xi} \: \one_{\{t_n<s\}}  \notag\\
    &\times  \bigl( \mathcal{F} G_{t-t_n}(\xi_1+\cdots+\xi_n) - \mathcal{F} G_{s-t_n}(\xi_1+\cdots+\xi_n) \bigr)^2 \prod_{j=1}^{n-1} \bigl| \mathcal{F} G_{t_{j+1}-t_j}(\xi_1+\cdots+\xi_j) \bigr|^2.
\end{align}
Since $|\partial_r \mathcal{F} G_r(\xi)| = |\cos(r|\xi|)| \le 1$,  we have
\begin{align*}
    \one_{\{t_n<s\}} \bigl| \mathcal{F} G_{t-t_n}(\xi_1+\cdots+\xi_n) - \mathcal{F} G_{s-t_n}(\xi_1+\cdots+\xi_n) \bigr|^2 \le |t-s|^2.
\end{align*}
Therefore, by Lemma \ref{Lem-max},
\begin{align*}
    I_2' &\le |t-s|^2 \int_{\Delta_n(t)^2}\ud \mathbf{t} \ud \mathbf{s} \int_{\mathbb{R}^n} \bigl| \mathcal{F} \one_{[-R,R]} \bigl( \textstyle\sum_{j=1}^n \xi_j \bigr) \bigr|^2 \prod_{j=1}^{n-1} |t_{j+1}-t_j|^2 \times \prod_{j=1}^n \mathcal{F} p_{|t_j-s_j|}(\xi_j) \ud \boldsymbol{\xi}  \\
    &\le |t-s|^2 \int_{\Delta_n(t)^2}\ud \mathbf{t} \ud \mathbf{s} \int_{\mathbb{R}^n} \bigl| \mathcal{F} \one_{[-R,R]}(\xi_n) \bigr|^2 \prod_{j=1}^{n-1} |t_{j+1}-t_j|^2 \times \prod_{j=1}^n \mathcal{F} p_{|t_j-s_j|}(\xi_j) \ud \boldsymbol{\xi} \\
    &\le R C^n |t-s|^2 \int_{\Delta_n(t)^2} \prod_{j=1}^{n-1} |t_{j+1}-t_j|^2 \prod_{j=1}^{n-1} |t_j-s_j|^{-1/2} \ud \mathbf{t} \ud \mathbf{s},
\end{align*}
where in the last inequality we used \eqref{ineq-norm-different-8} to integrate $\ud \xi_n$ and the scaling property to integrate $\ud \xi_{n-1},\dots,\ud \xi_1$ one by one.

Using again $\prod_{j=1}^{n-1} |t_{j+1}-t_j|^2 \le (n-1)^{-2(n-1)} t^{2(n-1)}$ (AM--GM inequality) and the fact that $\int_{[0,t]^{n-1}} \prod_{j=1}^{n-1} |t_j-s_j|^{-1/2} \ud s_1 \cdots \ud s_{n-1} \le C^{n-1} t^{(n-1)/2}$, we obtain
\begin{align} \label{ineq-norm-different-11}
    I_2' \le R C^n |t-s|^2 t^{(7n-3)/2} (n-1)^{-2(n-1)} (n!)^{-1}.
\end{align}

Substituting \eqref{ineq-norm-different-9} and \eqref{ineq-norm-different-11} into \eqref{ineq-norm-different-5}, we obtain
\begin{align*}
    &\left\| \int_{-R}^R \bigl( f_n^\sigma(\cdot;t,x) - f_n^\sigma(\cdot;s,x) \bigr) \ud x \right\|_{\mathcal{H}^{\otimes n}}^2\\
    &\qquad \le R C^n \bigl( t^{(7n-1)/2} + t^{(7n-3)/2} \bigr) n^{-n} (n!)^{-1} \bigl( |t-s| + |t-s|^2 \bigr).
\end{align*}
Substituting this inequality into \eqref{ineq-norm-different-F}, we arrive at
\begin{align*}
    &\bigl\| F_R(t) - F_R(s) \bigr\|_p\\
    &\le R^{1/2} \bigl( |t-s|^{1/2} + |t-s| \bigr) \sum_{n \ge 1} (p-1)^{n/2} C^{n/2} \bigl( t^{(7n-1)/2} + t^{(7n-3)/2} \bigr)^{1/2} n^{-n/2} \\
    &\le C_{T,p} \, R^{1/2} \bigl( |t-s|^{1/2} + |t-s| \bigr).
\end{align*}
This completes the proof.
\end{proof}

The next proposition establishes convergence of finite dimensional distributions.

\begin{proposition}\label{prop:conver-FDD}
Fix $T > 0$, for any $m \in \bN$, and any $0 \le t_1 < \ldots < t_m \le T$, the random vector $(R^{-1/2} F_R(t_1), \ldots, R^{-1/2} F_R(t_m))$ converges  in distribution to $(\cG(t_1), \ldots, \cG(t_m))$ as $R\to\infty$. 
\end{proposition}

\begin{proof}
By \eqref{F=deldl-1f}, we have
\[
F_R(t_i)=\delta\bigl(-DL^{-1}F_R(t_i)\bigr),
\]
and thus
\[
R^{-1/2}F_R(t_i)
=\delta\bigl(-R^{-1/2}DL^{-1}F_R(t_i)\bigr).
\]

By the multidimensional Stein bound \cite[Theorem~6.1.2]{Nourdin2012Normal} and \eqref{e:cova-cG}, for any \(h\in C_b^2(\mathbb{R}^m)\),
\begin{equation}\label{eq:stein-bound}
\begin{aligned}
&\Bigl|\mathbb{E}\bigl[h(R^{-1/2} F_R(t_1), \ldots, R^{-1/2} F_R(t_m))\bigr]
-\mathbb{E}\bigl[h(\mathcal{G}(t_1),\dots,\mathcal{G}(t_m))\bigr]\Bigr|\\
&\quad \le \frac{m}{2} \|h''\|_\infty
\bigg[
\sum_{i,j=1}^m
\mathbb{E}\left|
\bigl\langle R^{-1/2}DF_R(t_i),-R^{-1/2}DL^{-1}F_R(t_j)\bigr\rangle_{\mathcal{H}}
-K(t_i,t_j)
\right|^2
\bigg]^{1/2},
\end{aligned}
\end{equation}
where $$\|h''\|_\infty= \max_{i,j=1,\dots,m} \sup_{x\in\R^m} \left|\frac{\partial^2 h}{\partial x_i \partial x_j}(x)\right|.$$ 
Thus, it suffices to prove that for every \(i,j=1,\dots,m\),
\begin{equation}\label{eq:goal}
\mathbb{E}\left|
\frac{1}{R}
\bigl\langle DF_R(t_i),-DL^{-1}F_R(t_j)\bigr\rangle_{\mathcal{H}}
-K(t_i,t_j)
\right|^2
\longrightarrow 0,
\qquad R\to\infty.
\end{equation}

Fix \(i,j\) and set
\[
X_{R,ij}:=
\frac{1}{R}
\bigl\langle DF_R(t_i),-DL^{-1}F_R(t_j)\bigr\rangle_{\mathcal{H}}.
\]
Then
\begin{equation}\label{eq:decomp}
\mathbb{E}|X_{R,ij}-K(t_i,t_j)|^2
= \operatorname{Var}(X_{R,ij})
+\bigl|\mathbb{E} X_{R,ij}-K(t_i,t_j)\bigr|^2.
\end{equation}
By the duality formula
\[
\mathbb{E}\bigl\langle DF,-DL^{-1}G\bigr\rangle_{\mathcal{H}}
=\mathbb{E}[FG],
\]
we have
\[
\mathbb{E} X_{R,ij}
=
\frac{1}{R}\mathbb{E}\bigl[F_R(t_i)F_R(t_j)\bigr].
\]
By Theorem~\ref{th:main} (2),
\begin{equation}\label{eq:mean}
\bigl|\mathbb{E} X_{R,ij}-K(t_i,t_j)\bigr|\to 0.
\end{equation}

It remains to bound the variance. By Proposition \ref{prop:1.9},
\begin{equation}\label{eq:var-bound}
\operatorname{Var}\Bigl(
\bigl\langle DF_R(t_i),-DL^{-1}F_R(t_j)\bigr\rangle_{\mathcal{H}}
\Bigr)
\le 2A_1+2A_2,
\end{equation}
where
\begin{equation}\label{eq:A1}
\begin{aligned}
A_1
&=\int_{\mathbb{R}_+^6} \ud r\,\ud r'\,\ud s\,\ud s'\,\ud v\,\ud v'
\int_{\mathbb{R}^{6}} \ud w\,\ud w'\,\ud z\,\ud z'\,\ud y\,\ud y'\\
&\quad\times p_{|r-r'|}(w-w')p_{|s-s'|}(z-z')p_{|v-v'|}(y-y')\\
&\quad\times
\bigl\|D^2_{(r,w),(s,z)}F_R(t_i)\bigr\|_4
\bigl\|D^2_{(v,y),(s',z')}F_R(t_i)\bigr\|_4
\bigl\|D_{(r',w')}F_R(t_j)\bigr\|_4
\bigl\|D_{(v',y')}F_R(t_j)\bigr\|_4,
\end{aligned}
\end{equation}
and \(A_2\) is defined similarly with the roles of \(F_R(t_i)\) and \(F_R(t_j)\) interchanged.

By \eqref{ineq-DF-2} and \eqref{ineq-D2F-1}, we obtain
\begin{align}
\bigl\|D_{(r',w')}F_R(t_j)\bigr\|_4
&\le C_T\int_{-R}^{R}G_{t_j-r'}(x-w')\,\ud x,
\label{eq:D1}\\
\bigl\|D_{(v',y')}F_R(t_j)\bigr\|_4
&\le C_T\int_{-R}^{R}G_{t_j-v'}(x-y')\,\ud x,
\label{eq:D2}\\
\bigl\|
D^2_{(r,w),(s,z)}F_R(t_i)
\bigr\|_4
&\le
C_T
\int_{-R}^{R}
H_{t_i}(r,w;s,z;x) \,\ud x,
\label{eq:D2a}\\
\bigl\|
D^2_{(v,y),(s',z')}F_R(t_i)
\bigr\|_4
&\le
C_T
\int_{-R}^{R}
H_{t_i}(v,y;s',z';x)\,\ud x.
\label{eq:D2b}
\end{align}
Substituting \eqref{eq:D1}--\eqref{eq:D2b} into \eqref{eq:A1} and integrating the spatial variables in the order 
$$\ud x_4,\ud x_3,\ud x_2,\ud y',\ud y,\ud z',\ud w',\ud w,\ud z$$
and using
\[
\int_{\mathbb{R}}G_t(x)\,\ud x\le T,
\qquad
\int_{\mathbb{R}}p_t(x)\,\ud x\le 1,
\]
we arrive at
\[
A_1\le C_T R.
\]
The same argument yields \(A_2\le C_T R\). Therefore, from \eqref{eq:var-bound},
\[
\operatorname{Var}\Bigl(
\bigl\langle DF_R(t_i),-DL^{-1}F_R(t_j)\bigr\rangle_{\mathcal{H}}
\Bigr)
\le C_T R.
\]
Hence
\begin{equation}\label{eq:var-X}
\operatorname{Var}(X_{R,ij})
=
\frac{1}{R^2}
\operatorname{Var}\Bigl(
\bigl\langle DF_R(t_i),-DL^{-1}F_R(t_j)\bigr\rangle_{\mathcal{H}}
\Bigr)
\le \frac{C_T R}{R^2}
=
C_T R^{-1}\to 0.
\end{equation}
Combining \eqref{eq:decomp}, \eqref{eq:mean}, and \eqref{eq:var-X}, we obtain
\[
\mathbb{E}|X_{R,ij}-K(t_i,t_j)|^2\to 0,
\]
which proves \eqref{eq:goal}.
This completes the proof.
\end{proof}

\appendix

\section{Technical lemmas}\label{app:A}

The following is the maximal principle with respect to our noise \eqref{eq-covariance}, see \cite[Lemma 4.1]{Nualart2020Averaging}.

\begin{lemma} \label{Lem-max}
Let $g_1,g_2\in L^1(\R)$ be non-negative even functions. For $t>0$, 
\begin{align*}
    \sup_{\eta \in \bR} \int_{\bR} \cF g_1 (\xi+\eta) \cF g_2 (\xi+\eta) \cF p_t(\xi) \ud \xi
    = \int_{\bR} \cF g_1 (\xi) \cF g_2 (\xi) \cF p_t(\xi) \ud \xi.
\end{align*}
\end{lemma}

\begin{proof}
For any $\eta \in \bR$, by the change of variables, we have
\begin{align*}
    & \int_{\bR} \cF g_1 (\xi+\eta) \cF g_2 (\xi+\eta) \cF p_t(\xi) \ud \xi
    = \int_{\bR} \cF g_1 (\xi) \cF g_2 (\xi) \cF p_t(\xi-\eta) \ud \xi \\
    =& \int_{\bR} \cF (g_1 * g_2) (\xi) \cF p_t(\xi-\eta) \ud\xi
    = 2\pi\int_{\bR} (g_1 * g_2) (x) \cF^{-1} \left( \cF p_t(\cdot-\eta) \right)(x) \ud x \\
    =&2\pi \int_{\bR} (g_1 * g_2) (x) p_t(x) e^{i x \cdot \eta} \ud x
    \le 2\pi\int_{\bR} (g_1 * g_2) (x) p_t(x) \ud x \\
    =& \int_{\bR} \cF (g_1 * g_2) (\xi) \cF p_t(\xi) \ud\xi
    = \int_{} \cF g_1 (\xi) \cF g_2 (\xi) \cF p_t(\xi) \ud\xi,
\end{align*}
where we have used  Parseval's identity in the third and fifth equalities.
The proof is concluded by the observation that the equality holds if $\eta=0$.
\end{proof}

The following lemma is borrowed from \cite[Lemma A.1]{Balan2016Intermittency}.
\begin{lemma}\label{le:up-exp}
    For any $a>0$ and all $x>0$, there exist constants $c,C>0$ depending on $a$, such that
    \begin{equation*}
        \sum_0^\infty \frac{x^n}{(n!)^a} \le C \exp\left(c \: x^\frac{1}{a}\right).
    \end{equation*}
\end{lemma}

\begin{lemma}\label{le:sum-frac-ineq}
For every nonnegative integer $m$, define
\[
S_m = \sum_{\substack{a,b,c \ge 0 \\ a+b+c=m}} \frac{1}{a^{2a} b^{2b} c^{2c}},
\]
with the convention $0^0 = 1$. Then
\[
S_m \le \frac{(m+1)(m+2)}{2} \left( \frac{3}{m} \right)^{2m}.
\]
\end{lemma}

\begin{proof}
Let 
\begin{equation*}
    f(x)=
    \begin{cases}
        x \ln x, &\text{if } x>0,\\
        0, &\text{if } x=0.
    \end{cases}
\end{equation*}
Since $f''(x) = \frac{1}{x} > 0$,
the function $f$ is convex on $[0,+\infty)$.

For nonnegative integers $a,b,c$ with $a+b+c=m$, applying Jensen's inequality, we obtain
\[
\frac{f(a)+f(b)+f(c)}{3} \ge f\!\left( \frac{a+b+c}{3} \right).
\]
Hence, we have $a\ln a + b\ln b + c\ln c \ge m \ln \frac{m}{3}$ and then
\[
\frac{1}{a^{2a} b^{2b} c^{2c}} \le \left( \frac{3}{m} \right)^{2m}.
\]

The number of nonnegative integer triples $(a,b,c)$ with $a+b+c=m$ is
\[
\binom{m+2}{2} = \frac{(m+1)(m+2)}{2}.
\]
Summing the above bound over all such triples gives
\[
S_m
= \sum_{\substack{a,b,c \ge 0 \\ a+b+c=m}}
\frac{1}{a^{2a} b^{2b} c^{2c}}
\le
\frac{(m+1)(m+2)}{2} \left( \frac{3}{m} \right)^{2m}.
\]
This completes the proof.
\end{proof}

\subsection*{Acknowledgment} Yuhui Guo is partially supported by the National Natural Science Foundation of China (No.\ 12601260). Wangjun Yuan is partially supported by a grant of the Department of Science and Technology of Guangdong Province (No.\ 2024QN11X161), the National Natural Science Foundation of China (No.\ 12501183), and the Guangdong Basic and Applied Basic Research Foundation (No.\ 2026A1515030040).

\section*{Statements and Declarations}

The research questions and mathematical results were developed by the authors. The authors take full responsibility for the content of the manuscript.
The authors used ChatGPT (OpenAI) for language editing, grammar checking, and proofreading during the preparation of this manuscript.

\addcontentsline{toc}{section}{References}
\bibliographystyle{plain}
\bibliography{ref}

\begin{thebibliography}{10}

\bibitem{Balan2024HyperbolicTAMS}
Raluca Balan and Guangqu Zheng.
\newblock Hyperbolic {A}nderson model with {L}\'evy white noise: spatial
  ergodicity and fluctuation.
\newblock {\em Trans. Amer. Math. Soc.}, 377(6):4171--4221, 2024.

\bibitem{Balan2022Exact}
Raluca~M. Balan, Le~Chen, and Xia Chen.
\newblock Exact asymptotics of the stochastic wave equation with
  time-independent noise.
\newblock {\em Ann. Inst. Henri Poincar\'e{} Probab. Stat.}, 58(3):1590--1620,
  2022.

\bibitem{Balan2016Intermittency}
Raluca~M. Balan and Daniel Conus.
\newblock Intermittency for the wave and heat equations with fractional noise
  in time.
\newblock {\em Ann. Probab.}, 44(2):1488--1534, 2016.

\bibitem{Balan2025Gaussian}
Raluca~M. Balan, Jingyu Huang, Xiong Wang, Panqiu Xia, and Wangjun Yuan.
\newblock Gaussian fluctuations for the wave equation under rough random
  perturbations.
\newblock {\em Stochastic Process. Appl.}, 182:Paper No. 104569, 22, 2025.

\bibitem{Balan2015SPDEs}
Raluca~M. Balan, Maria Jolis, and Llu\'is Quer-Sardanyons.
\newblock S{PDE}s with affine multiplicative fractional noise in space with
  index {$\frac14<H<\frac12$}.
\newblock {\em Electron. J. Probab.}, 20:no. 54, 36, 2015.

\bibitem{Balan2022The}
Raluca~M. Balan, David Nualart, Llu\'is Quer-Sardanyons, and Guangqu Zheng.
\newblock The hyperbolic {A}nderson model: moment estimates of the {M}alliavin
  derivatives and applications.
\newblock {\em Stoch. Partial Differ. Equ. Anal. Comput.}, 10(3):757--827,
  2022.

\bibitem{Balan2017Hyperbolic}
Raluca~M. Balan and Jian Song.
\newblock Hyperbolic {A}nderson model with space-time homogeneous {G}aussian
  noise.
\newblock {\em ALEA Lat. Am. J. Probab. Math. Stat.}, 14(2):799--849, 2017.

\bibitem{Balan2022Spatial}
Raluca~M. Balan and Wangjun Yuan.
\newblock Spatial integral of the solution to hyperbolic {A}nderson model with
  time-independent noise.
\newblock {\em Stochastic Process. Appl.}, 152:177--207, 2022.

\bibitem{Balan2023Central}
Raluca~M. Balan and Wangjun Yuan.
\newblock Central limit theorems for heat equation with time-independent noise:
  the regular and rough cases.
\newblock {\em Infin. Dimens. Anal. Quantum Probab. Relat. Top.}, 26(2):Paper
  No. 2250029, 47, 2023.

\bibitem{Balan2024Hyperbolic}
Raluca~M. Balan and Wangjun Yuan.
\newblock Hyperbolic {A}nderson model with time-independent rough noise:
  {G}aussian fluctuations.
\newblock {\em Electron. J. Probab.}, 29:Paper No. 177, 52, 2024.

\bibitem{Billingsley1999Convergence}
Patrick Billingsley.
\newblock {\em Convergence of probability measures}.
\newblock Wiley Series in Probability and Statistics: Probability and
  Statistics. John Wiley \& Sons, Inc., New York, second edition, 1999.
\newblock A Wiley-Interscience Publication.

\bibitem{Bola2021Averaging}
Raul Bola\~nos Guerrero, David Nualart, and Guangqu Zheng.
\newblock Averaging 2d stochastic wave equation.
\newblock {\em Electron. J. Probab.}, 26:Paper No. 102, 32, 2021.

\bibitem{Chen2015Moment}
Le~Chen and Robert~C. Dalang.
\newblock Moment bounds and asymptotics for the stochastic wave equation.
\newblock {\em Stochastic Process. Appl.}, 125(4):1605--1628, 2015.

\bibitem{Chen2023Interpolating}
Le~Chen and Nicholas Eisenberg.
\newblock Interpolating the stochastic heat and wave equations with
  time-independent noise: solvability and exact asymptotics.
\newblock {\em Stoch. Partial Differ. Equ. Anal. Comput.}, 11(3):1203--1253,
  2023.

\bibitem{Chen2025Solving}
Xia Chen, Aur\'elien Deya, Jian Song, and Samy Tindel.
\newblock Solving the hyperbolic {A}nderson model 1: {S}korohod setting.
\newblock {\em Ann. Inst. Henri Poincar\'e{} Probab. Stat.}, 61(3):1794--1814,
  2025.

\bibitem{Da1992Stochastic}
Giuseppe Da~Prato and Jerzy Zabczyk.
\newblock {\em Stochastic equations in infinite dimensions}, volume~44 of {\em
  Encyclopedia of Mathematics and its Applications}.
\newblock Cambridge University Press, Cambridge, 1992.

\bibitem{Dalang1999Extending}
Robert~C. Dalang.
\newblock Extending the martingale measure stochastic integral with
  applications to spatially homogeneous s.p.d.e.'s.
\newblock {\em Electron. J. Probab.}, 4:no. 6, 29, 1999.

\bibitem{Delgado2020A}
Francisco Delgado-Vences, David Nualart, and Guangqu Zheng.
\newblock A central limit theorem for the stochastic wave equation with
  fractional noise.
\newblock {\em Ann. Inst. Henri Poincar\'e{} Probab. Stat.}, 56(4):3020--3042,
  2020.

\bibitem{Ebina2024Central}
Masahisa Ebina.
\newblock Central limit theorems for nonlinear stochastic wave equations in
  dimension three.
\newblock {\em Stoch. Partial Differ. Equ. Anal. Comput.}, 12(2):1141--1200,
  2024.

\bibitem{Ebina2025Central}
Masahisa Ebina.
\newblock Central limit theorems for stochastic wave equations in high
  dimensions.
\newblock {\em Electron. J. Probab.}, 30:Paper No. 60, 56, 2025.

\bibitem{Huang2020A}
Jingyu Huang, David Nualart, and Lauri Viitasaari.
\newblock A central limit theorem for the stochastic heat equation.
\newblock {\em Stochastic Process. Appl.}, 130(12):7170--7184, 2020.

\bibitem{Huang2020Gaussian}
Jingyu Huang, David Nualart, Lauri Viitasaari, and Guangqu Zheng.
\newblock Gaussian fluctuations for the stochastic heat equation with colored
  noise.
\newblock {\em Stoch. Partial Differ. Equ. Anal. Comput.}, 8(2):402--421, 2020.

\bibitem{Nourdin2012Normal}
Ivan Nourdin and Giovanni Peccati.
\newblock {\em Normal approximations with {M}alliavin calculus}, volume 192 of
  {\em Cambridge Tracts in Mathematics}.
\newblock Cambridge University Press, Cambridge, 2012.
\newblock From Stein's method to universality.

\bibitem{Nourdin2009Second}
Ivan Nourdin, Giovanni Peccati, and Gesine Reinert.
\newblock Second order {P}oincar\'e{} inequalities and {CLT}s on {W}iener
  space.
\newblock {\em J. Funct. Anal.}, 257(2):593--609, 2009.

\bibitem{Nualart2006TheMalliavin}
David Nualart.
\newblock {\em The {M}alliavin calculus and related topics}.
\newblock Probability and its Applications (New York). Springer-Verlag, Berlin,
  second edition, 2006.

\bibitem{Nualart2018Introduction}
David Nualart and Eulalia Nualart.
\newblock {\em Introduction to {M}alliavin calculus}, volume~9 of {\em
  Institute of Mathematical Statistics Textbooks}.
\newblock Cambridge University Press, Cambridge, 2018.

\bibitem{Nualart2022Quantitative}
David Nualart, Panqiu Xia, and Guangqu Zheng.
\newblock Quantitative central limit theorems for the parabolic {A}nderson
  model driven by colored noises.
\newblock {\em Electron. J. Probab.}, 27:Paper No. 120, 43, 2022.

\bibitem{Nualart2020Averaging}
David Nualart and Guangqu Zheng.
\newblock Averaging {G}aussian functionals.
\newblock {\em Electron. J. Probab.}, 25:Paper No. 48, 54, 2020.

\bibitem{Nualart2022Central}
David Nualart and Guangqu Zheng.
\newblock Central limit theorems for stochastic wave equations in dimensions
  one and two.
\newblock {\em Stoch. Partial Differ. Equ. Anal. Comput.}, 10(2):392--418,
  2022.

\bibitem{Shen2021Scaling}
Hao Shen, Jian Song, Rongfeng Sun, and Lihu Xu.
\newblock Scaling limit of a directed polymer among a {P}oisson field of
  independent walks.
\newblock {\em J. Funct. Anal.}, 281(5):Paper No. 109066, 55, 2021.

\bibitem{Song2025On}
Jian Song, Meng Wang, and Wangjun Yuan.
\newblock On a class of stochastic fractional heat equations.
\newblock {\em Proc. Amer. Math. Soc.}, 153(1):341--356, 2025.

\bibitem{Walsh1986An}
John~B. Walsh.
\newblock An introduction to stochastic partial differential equations.
\newblock In {\em \'Ecole d'\'et\'e{} de probabilit\'es de {S}aint-{F}lour,
  {XIV}---1984}, volume 1180 of {\em Lecture Notes in Math.}, pages 265--439.
  Springer, Berlin, 1986.

\bibitem{wang2026central}
Meng Wang and Wangjun Yuan.
\newblock Central limit theorems for stochastic heat equation driven by
  {G}aussian noise with heat-kernel covariance.
\newblock {\em arXiv preprint arXiv:2610.04941}, 2026.

\end{thebibliography}
 
\end{document}